\documentclass[11pt,letterpaper,reqno]{amsart}
\usepackage{amsmath,amssymb,graphicx,xcolor,mathrsfs,booktabs,array,longtable,placeins,hyperref}
\ifdefined\pdfmapfile
\pdfmapfile{=cm.map}\pdfmapfile{+cmextra.map}\pdfmapfile{+symbols.map}\pdfmapfile{+euler.map}\pdfmapfile{+rsfs.map}
\fi
\definecolor{inklink}{HTML}{21515D}
\hypersetup{pdflang={en-US},colorlinks=true,linkcolor=inklink,citecolor=inklink,urlcolor=inklink,
pdfauthor={Ernesto Lupercio},
pdftitle={The arithmetic of sandpile avalanches on the square lattice}}
\newcommand{\Z}{\mathbb Z}
\newcommand{\N}{\mathbb N}
\newtheorem{theorem}{Theorem}[section]
\newtheorem{lemma}[theorem]{Lemma}
\newtheorem{proposition}[theorem]{Proposition}
\newtheorem{corollary}[theorem]{Corollary}
\theoremstyle{remark}
\newtheorem{remark}[theorem]{Remark}
\newtheorem*{creditremark}{Remark}
\newtheorem{example}[theorem]{Example}

\DeclareUnicodeCharacter{00A7}{\ensuremath{\mathsection}}
\numberwithin{equation}{section}
\newcommand{\DukeFigure}[2]{%
  \leavevmode\pdfliteral page{/Figure << /Alt (\pdfescapestring{#1}) /ActualText (\pdfescapestring{#1}) >> BDC}%
  #2%
  \pdfliteral page{EMC}}
\begin{document}
\title[The arithmetic of sandpile avalanches]{The arithmetic of sandpile avalanches\\ on the square lattice}
\author{Ernesto Lupercio}
\address{Departamento de Matem\'aticas, Cinvestav-IPN, Ciudad de M\'exico, Mexico}
\date{December 3, 2026}
\thanks{Use of generative AI tools. The author used ChatGPT (OpenAI), Claude (Anthropic), and Gemini (Google) to assist with checking arguments and references, revising the exposition, and carrying out numerical calculations. Claude carried out the computer search that found the periodic tables in Examples~\ref{ex:pointed-wave} and~\ref{ex:plane-wedge} and suggested the argument for Corollary~\ref{cor:binary-finite}. AI-assisted review suggested Corollary~\ref{cor:phase-drift} and its proof and the transverse-slab argument in Proposition~\ref{thm:wall}. AI assistance also contributed to the finite collar test in Section~\ref{sec:questions}, its verification on the staircase table, and the checks of the signed extensions and of the one-counter reduction. The author takes responsibility for the manuscript.}

\begin{abstract}
When finitely many grains are added to a nonnegative doubly periodic sandpile on the square lattice, either every site topples infinitely often or a single bound holds for the number of topplings at every site. In the bounded case, finitely many nested rational cones divide the plane into regions on which the toppling counts and final heights are periodic, apart from a finite set and finitely many strips. Along each end of a strip the counts are ultimately periodic, and the periodic height tables that occur in the regions belong to an eventually periodic sequence computable from the background. This description makes the graph of the bounded toppling count definable in Presburger arithmetic and thus gives a finite certificate whenever a site falls short of a prescribed number of topplings. Since reaching the prescribed number has a finite witness as well, vertex prediction is decidable for every input. In three dimensions even the first toppling at a specified site is undecidable, while on the square lattice it remains open whether one can decide which side of the dichotomy holds.
\end{abstract}

\maketitle
\enlargethispage{2pt}

\section{Introduction}\label{sec:intro}

Bak, Tang and Wiesenfeld~\cite{BTW} introduced the sandpile model to study how adding grains one at a time can produce avalanches of widely different sizes. In Dhar's abelian form of the model~\cite{Dhar}, a site of the square lattice holding at least four grains may topple by giving one grain to each of its four neighbours. On a finite square, grains that cross the boundary are lost and the pile eventually comes to rest. Since the number of times each site topples is independent of the order of toppling, we can find that number by letting the pile settle.

On the whole square lattice we can still describe the initial pile by a finite table whenever its heights repeat in two independent directions, but an avalanche can now travel arbitrarily far. Suppose, for example, that every fourth horizontal row has three grains at each site and the intervening rows are empty. Adding a grain to one of the occupied rows starts an avalanche that travels along it in both directions, toppling each site of the row once, while the sites immediately above and below receive one grain apiece and never topple.

To see this, take the source to be the origin and the occupied rows to be $y\equiv0\pmod4$, so that successive topplings along $y=0$ can reach any site of that row. Suppose that only sites on the source row have toppled so far and that each has toppled at most once. A site that has already toppled has sent out four grains and received at most one from each of its two neighbours on the row, leaving it with at most two. Meanwhile, each site of the adjacent rows started empty and has received at most one grain, and every other site off the source row retains its initial height. The next toppling, if there is one, must therefore be at a new site of the source row.

For a pile with initial heights $H$, the \emph{odometer} $u_H(x)$ counts the topplings at $x$ and may take the value infinity. When the counts are finite, the height left at $x$ is $H(x)+\Delta u_H(x)$, where $\Delta f(x)=\sum_{y\sim x}f(y)-4f(x)$. In the row example infinitely many sites topple, yet a single bound holds throughout the lattice because none of them topples twice. Our first theorem gives such a uniform bound whenever even one site topples only finitely often after a finite addition to a nonnegative periodic pile.

\begin{theorem}[The dichotomy]\label{thm:dichotomy}
Let $H=H_{\rm per}+\sigma$ on $\Z^2$, where $H_{\rm per}$ is a
nonnegative doubly periodic integer table and $\sigma$ is a
nonnegative integer addition of finite support. Exactly one of the
following holds.
\begin{enumerate}
\item[\textup{(i)}] Every site topples infinitely often.
\item[\textup{(ii)}] The odometer is bounded and its graph is definable in the arithmetic of the integers with addition and order. There is a finite nested family of closed convex cones, beginning with the whole plane. Their common vertex is the origin, each has nonempty interior, and their boundary rays have rational directions. Between successive cones, and on the innermost cone, the toppling counts and the final heights each agree with a periodic table, apart from a finite set and finitely many strips of bounded width and rational direction. Towards either end of each strip the toppling counts are ultimately periodic along its length. The periodic background itself stabilizes, and its stabilized heights determine a computable sequence containing the height table of every region.

\end{enumerate}
\end{theorem}

\begin{corollary}[Vertex prediction]\label{thm:vertex}
For the inputs of Theorem~\ref{thm:dichotomy} and a given site $q$,
one can decide whether $q$ topples at least $a$ times for any integer
$a\ge1$. One can compute $u_H(q)$ whenever it is finite, and the final
height at $q$ in case \textup{(ii)}. Case \textup{(ii)} is semidecidable.
\end{corollary}
For finite additions we do not know how to decide which alternative holds, or whether the total number of topplings is finite. We return to both questions in Section~\ref{sec:questions}.

Cairns proved that on $\Z^3$ even the first toppling at the origin is undecidable for a periodic pile with finitely many grains added~\cite{Cairns}\cite[Sections~1.6 and~4, Theorem~2]{CairnsVtwo}. Her construction lays out a circuit in a periodic array of cells so that a signal reaches the origin precisely when the encoded machine halts. For the ordinary planar sandpile she conjectured decidability of halting under finite additions and removals~\cite[Section~2.5]{CairnsVtwo}.

The same construction works on a slab $\Z^2\times\{0,\ldots,n-1\}$ with $n\ge3$~\cite[Section~1.2]{CairnsVtwo}. On $\Z^2$ itself, Cairns obtains a crossing by giving a periodic array of vertices separate counters for horizontal and vertical messages, so that the two signals can pass through the same vertex independently. Vertex prediction is therefore undecidable for periodic planar abelian networks with these two kinds of message~\cite[Section~2.5.1, Figure~7]{CairnsVtwo}. Thus the slab construction uses the extra lattice direction, while the planar construction uses two kinds of message.

\begin{figure}[htbp]
\centering
\DukeFigure{Two lattice plots mark the sources with rings. In the left plot a wedge opens to the left. Its sites topple once, except for three adjacent sites near the tip that topple twice. In the right plot the first wave follows a periodic grid. The second adds one toppling in a downward-opening staircase wedge, apart from a single site near its tip.}{%
\includegraphics[width=.91\linewidth]{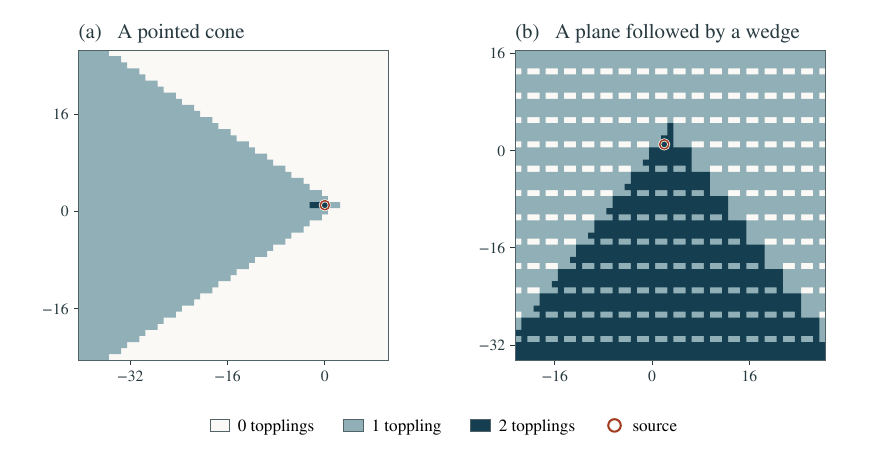}}
\caption{Exact odometers for two finite additions. Three grains are added at the marked site in the left panel and four in the right. A site of count two has toppled in both waves.}
\label{fig:wedges}
\end{figure}

The two sources in Figure~\ref{fig:wedges} both topple twice, yet their avalanches have different shapes. On the left the first wave fills a wedge whose vertex lies two steps to the right of the source, and only three sites topple again. On the right the first wave spreads along a periodic grid across the plane, while the second fills the staircase shown, apart from one site near its vertex. Deep inside the staircase each site sends one grain to each neighbour and receives one in return, so the final heights there have the same periodic pattern as outside. Examples~\ref{ex:pointed-wave} and~\ref{ex:plane-wedge} give both odometers on the whole lattice.

\FloatBarrier
\subsection{Where planarity enters}
In a single wave a site enters as soon as enough of its four neighbours are occupied. Whenever enough neighbours enter to meet the threshold, the last of the required neighbours enters at a finite stage, so the set reached by the wave is closed under the rule. Now suppose that an occupied circuit surrounds a site that never enters. Any path from that site to the exterior must meet the circuit, so its component in the vacant set is finite. Every neighbour just outside the component is already occupied, and filling the rest of the lattice would therefore give no site inside a new occupied neighbour. We call such a set of vacant sites a \emph{fort}. This is the first use of planarity, for in the cubic lattice a path can leave the plane of the circuit and reach the exterior without crossing it.

Prediction depends on which signals the lattice can carry and on what we observe at a site. On the ordinary square lattice, two one-grain signals cannot implement a planar crossover with alternating boundary terminals if we read their arrival from the presence of a toppling~\cite{GG}. This obstruction leaves open how a computation might use several topplings at one site. For finite piles, the parallel complexity of prediction depends on the dimension~\cite{MN,FP}. Other neighbourhoods admit other gates, and observing a toppling at a prescribed time adds a clock to the problem~\cite{GM,CVMoore,CVTimed}. Nonuniform and weighted crossing gates have also been studied~\cite{CVWeighted}. For strict-majority bootstrap percolation on a finite graph of maximum degree at most four, Goles, Montealegre-Barba and Todinca give a parallel algorithm for deciding whether a specified vertex ever becomes active~\cite{GMT}. For freezing cellular automata, Goles, Ollinger and Theyssier exhibit a two-dimensional rule for which deciding the state at a prescribed time is P-complete~\cite{GOT}.

\subsection{The structure of the counts}
When a finite addition to a stable periodic background has a finite odometer, its values at the sources determine it everywhere, since every other count can be recovered by taking the least field consistent with those source counts (Proposition~\ref{prop:source}).

\begin{samepage}
With two grains at every site, adding one grain at the origin leaves the pile stable. Suppose instead that, starting from the same pile, we assign one toppling to the origin and none elsewhere. Subtracting the four outgoing grains leaves height $-2$ at the origin, while its four neighbours have height three and every other site still has height two. The value $-2$ is allowed because we require the counts to meet the prescription and the resulting heights to be at most three.\par
\end{samepage}

For a stable periodic table $b$ of heights in $\{0,1,2,3\}$, prescribe a lower bound $g(x)$ on the count at $x$, where $g$ is a nonnegative integer field of finite support. Write $N(x)$ for the four neighbours of $x$. A nonnegative integer field $F$ is \emph{admissible} for $(b,g)$ if
\begin{equation}\label{eq:obstacle}
               F\ge g,\qquad b+\Delta F\le3.
\end{equation}
Write $C_b(g)$ for the least admissible field. The constant field $\max g$ is admissible, so $C_b(g)\le\max g$.

\begin{samepage}
\begin{theorem}[Structure of the least count field]\label{thm:structure}
For every stable doubly periodic $b$ and finitely supported nonnegative integer $g$, the graph of $C_b(g)$ is definable in Presburger arithmetic. There is a finite nested sequence of full-dimensional closed rational convex cones starting with $\mathbb R^2$. On each successive difference, and on the smallest cone, $C_b(g)$ agrees with a periodic table outside a finite set and finitely many rational strips of bounded width. On each end of these strips the count field is ultimately periodic in the longitudinal direction.
\end{theorem}
\end{samepage}

We may take the origin as the common vertex of the cones, since widening the strip along an edge accounts for any bounded displacement of that edge. Outside a finite central set the nonparallel strips are disjoint, so after combining the parallel strips we are left with ends of finite transverse width, each extending in one direction.

Presburger arithmetic is the first-order theory of the integers with addition and order. Its definable sets include rational lattice cones and periodic tables, and its sentences have a decision procedure~\cite{Pres,GS}. Theorem~\ref{thm:structure} gives the existence of a formula defining the graph of $C_b(g)$, although it remains open whether such a formula can be constructed from $b$ and $g$.

To certify a negative answer to vertex prediction, it suffices to exhibit a nonnegative integer field $F$ such that $H+\Delta F\le3$ everywhere and $F(q)<a$, since least action (Lemma~\ref{lem:least}) then gives $u_H(q)\le F(q)<a$. Whenever the threshold is missed, the odometer itself supplies such a field, and its graph has a finite description in the integers with addition and order. This is what makes it possible to search for a negative certificate in parallel with a legal history witnessing a positive answer, as we do in Section~\ref{sec:counts}.

\subsection{Outline of the proof}
With one prescribed count at one site, a site enters once it has enough occupied neighbours, and the fort argument shows that every site enclosed by an occupied circuit must enter unless it has a finite protecting fort. The difficulty is to find a large circuit when we have observed activity at only one site. In a region with a periodic rule, no pins and no confining wall, Theorem~\ref{thm:penetration} gives a circuit enclosing a square of any prescribed size, provided the observation lies sufficiently far from the boundary. The square it encloses may be centred elsewhere in the region.

Separators enter the planar argument twice. In Section~\ref{sec:binary-geometry} they produce a finite seed that reproduces a translate of itself whenever an infinite avalanche has bounded treewidth. A slab cut in the closure generated by all two-sided translates of this seed gives the wall criterion used in Section~\ref{sec:penetration}. There the separators serve a different purpose. If activity reached the centre of a sufficiently large pin-free square without forming a circuit enclosing a square of the prescribed size, the absence of a wall would force the branches leading back to the outer boundary to divide repeatedly, producing more disjoint branches than the square has sites.

The directions in which an occupied disk can move in a homogeneous periodic region are governed by the propagation cone, which we define in Section~\ref{sec:cones} using the supporting directions of forts. Stable directions also occur in homogeneous bootstrap growth~\cite{BSU,BDMS}, but here the threshold can depend on the residue class of the site. The six-site table in Example~\ref{ex:proper-halfplane}, for instance, has just one obstructing normal, so its propagation cone is a halfplane.

Disk motion fills every closed angular sector strictly inside this cone, but the argument loses control of sites whose directions approach an edge. To bound that loss, Appendix~\ref{sec:game} applies the one-counter energy-game theorem of Abdulla and coauthors~\cite[Theorem~5]{AAG} to a seed that reproduces a translate of itself. Proposition~\ref{thm:binary} writes the closure of any finite seed as a finite set together with finitely many closures of reproducing seeds, so Corollary~\ref{cor:binary-definable} gives a Presburger description of the whole closure. In the proper-cone case of Theorem~\ref{thm:cone}(2), it follows that the missing susceptible sites form a finite union of linear sets. Since a piece extending in an interior direction would contradict disk motion, the infinite pieces stay within a fixed distance of the boundary. Lemma~\ref{lem:transfer} uses this collar when it carries a wave to the edge of the next cone.

To reach several prescribed counts we raise the cap one unit at a time, so that each increment follows a binary rule with the heights left by the preceding stage. Section~\ref{sec:binary} supplies the possible periodic tables, and the local penetration theorem lets us apply the homogeneous cone calculation deep inside a region with one of these tables. To reach a common boundary ray of two successive cones in Section~\ref{sec:layers}, we replay part of a finite derivation on one side of a cut. A finite-state argument on the remaining strips completes Theorem~\ref{thm:layers}, whose geometric conclusion gives Theorem~\ref{thm:structure}.

\begin{figure}[htbp]
\centering
\DukeFigure{The one-counter theorem gives definability for translating seeds. Decomposition into closures of reproducing seeds extends this to one-wave definability and also leads to wall extraction. Wall extraction gives local penetration. It also gives the unbounded treewidth which, together with one-wave definability, enters the collar proof. The collar gives boundary transfer, which joins local penetration in the wave induction. The successive phases yield the count structure and the dichotomy, and the latter gives vertex prediction.}{%
\includegraphics[width=.98\linewidth]{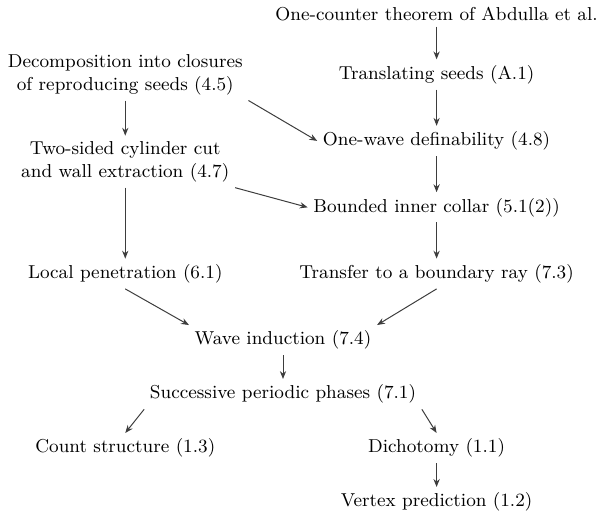}}
\caption{Selected dependencies in the proof of the dichotomy and vertex prediction. Wall extraction gives both local penetration and the unbounded treewidth used in Theorem~\ref{thm:cone}(2). For a proper cone, Corollary~\ref{cor:binary-definable} supplies the arithmetic description that bounds the missing sites along its edges.}
\label{fig:dependencies}
\end{figure}

Figure~\ref{fig:dependencies} records the steps of the proof. Section~\ref{sec:examples} returns to the physical model and treats finite removals on a stable background as well as finite additions to a periodic integer background. We conclude with the halting questions and the uniformity of the geometric description.

\FloatBarrier
\section{Counts and finite certificates}\label{sec:counts}

A finite legal sequence can show that $q$ topples at least $a$ times, whereas to certify that it topples fewer than $a$ times we need a bound on every legal sequence. A stabilizing field whose value at $q$ is less than $a$ gives such a bound even when it is positive at infinitely many sites.

Write $N(x)$ for the four nearest neighbours of $x$, and put $\N=\{0,1,\ldots\}$. For initial heights $H$, let $u_H(x)$ be the supremum of the number of times $x$ topples in a finite legal play. The resulting function $u_H$, which takes values in the nonnegative integers or infinity, is the odometer. For the line example of Section~\ref{sec:intro} it is one on the row through the source and zero elsewhere.

\paragraph{Legal histories.}
We can recover these suprema by toppling every currently unstable site once in each parallel round. To recover the counts on a finite set $Y$ through round $T$, keep in each round $j$, for $1\le j\le T$, the scheduled topplings within graph distance $T-j$ of $Y$. Each retained site starts its round at its scheduled height, since this finite list includes every earlier toppling there and at its four neighbours. Topplings at other sites in the same round can only help, so we may perform the retained topplings one by one and obtain on $Y$ exactly the parallel counts through round $T$.

Conversely, we compare the counts in a finite legal play with the parallel counts, taking the events of the play in order. Suppose the parallel counts already dominate those just before an event at $x$. If $x$ has toppled equally often in the two histories, the neighbours have sent it at least as many grains in the parallel process as before this event in the given play, so it topples in the next round. Induction therefore gives a finite round whose counts dominate the entire play. Together the two comparisons identify the parallel limits with $u_H$, even when infinitely many sites were initially unstable.

We shall use the following form of least action, as in the sandpile growth argument of Fey, Levine and Peres~\cite{FLP}.
\begin{lemma}[Least action]\label{lem:least}
If $F:\Z^2\longrightarrow\N$ satisfies $H+\Delta F\le3$, then $u_H\le F$. If $u_H$ is finite at every site, it satisfies this inequality and is its least nonnegative integer solution.
\end{lemma}
\begin{proof}
If a finite play were to exceed $F$, then just before the first such event at a site $x$ its count would equal $F(x)$ and each neighbour $y$ would have toppled at most $F(y)$ times. The height at $x$ would therefore be at most $H(x)+\Delta F(x)\le3$, which rules out the proposed toppling. If every parallel count has a finite limit, then for each $x$ we can choose a round by which $x$ and its four neighbours have attained their limits. The height at $x$ must be stable, since another toppling would otherwise occur in the next round. We obtain $H+\Delta u_H\le3$, and the first comparison gives leastness.
\end{proof}

To construct $C_b(g)$, start with $V=g$ and in each round increase $V(x)$ by one wherever $b(x)+\Delta V(x)\ge4$. At the first proposed increase past an admissible field the height would be at most three, as in Lemma~\ref{lem:least}, so every admissible field bounds the iterates. In particular the constant $\max g$ bounds them. For each site $x$, the five integer counts at $x$ and its neighbours are nondecreasing and bounded, so all five eventually settle at their values in the limiting field $V_\infty$. If $b(x)+\Delta V_\infty(x)\ge4$, the rule would increase the count at $x$ in the very next round, although all five counts have already settled. Hence $V_\infty$ is admissible and equals $C_b(g)$. Each increase occurs after finitely many rounds and has a finite derivation from the initial counts prescribed in $g$. At constant height three, for instance, prescribing one count at the origin makes it spread along every finite nearest-neighbour path.

\begin{proposition}[Restriction to the sources]\label{prop:source}
Let $H=b+\sigma$ where $b$ is stable and periodic, and $\sigma\ge0$ has finite support $D_\sigma$. Write $u=u_H$ and suppose $u(q)<a$. If $D_\sigma$ is nonempty then
\begin{equation}
 u=C_b(u\mathbf1_{D_\sigma}),\qquad
 \max_x u(x)=\max_{z\in D_\sigma}u(z)
 \le a\,4^{\max_{z\in D_\sigma}\|z-q\|_1}-1.
 \label{eq:source}
\end{equation}
If $D_\sigma$ is empty then $u=0$.
\end{proposition}
\begin{proof}
If a site with finite count had a neighbour that toppled infinitely often, it would continue to receive grains after its last toppling and would eventually have to topple again in the parallel process. By connectedness $u$ is therefore finite at every site, and for neighbours $x,y$ stability gives
\[
 u(y)\le\sum_{z\in N(x)}u(z)\le 4u(x)+3-H(x)\le4u(x)+3 .
\]
Iterating this inequality along a shortest path from $q$ gives $u(z)+1\le 4^{\|z-q\|_1}(u(q)+1)$, where $u(q)+1\le a$ by hypothesis.

The inequality $\sigma\ge0$ makes the field $u$ a stabilizing bound for $b$, so
$V_{\rm src}=C_b(u\mathbf1_{D_\sigma})\le u$ with equality at each source by the prescription there. At a source the central counts agree while the neighbouring counts of $V_{\rm src}$ can only be smaller, giving $H+\Delta V_{\rm src}\le H+\Delta u\le3$. Elsewhere $H=b$, so the defining inequality for $V_{\rm src}$ suffices and Lemma~\ref{lem:least} gives $u\le V_{\rm src}$. For nonempty $D_\sigma$ the constant $\max_{D_\sigma}u$ bounds the prescribed closure and a source attains that value. If $D_\sigma$ is empty, the initial table is already stable.
\end{proof}

\begin{proof}[Proof of Theorem~\ref{thm:dichotomy}]
A site with finite count has only neighbours with finite count by the argument in Proposition~\ref{prop:source}, so either all counts are infinite or all are finite. In the finite case, identify sites differing by a period of $H_{\rm per}$ and topple the background in parallel on the resulting torus. Each residue keeps its four physical neighbour incidences, so the rounds on the torus lift to periodic rounds on the plane. Since mass is conserved and heights stay nonnegative, only finitely many torus states are possible. If an unstable state repeated, the toppling counts over one period would form a nonzero nonnegative harmonic function on the connected torus, hence a positive constant by the maximum principle. Repeating the period would then make every site of the lift reach every finite threshold, and the finite histories witnessing these topplings would remain legal after adding $\sigma$, contrary to finiteness.

Let $u_{\rm per}$ be the lifted torus counts and $b=H_{\rm per}+\Delta u_{\rm per}$ the resulting stable table. Every finite history on $H_{\rm per}$ is legal on $H$, so $u_{\rm per}\le u_H$ and the difference $u_H-u_{\rm per}$ is a nonnegative stabilizing bound for $b+\sigma$. By Lemma~\ref{lem:least} we obtain $u_{b+\sigma}\le u_H-u_{\rm per}$, so the residual odometer is finite. Adding $u_{\rm per}$ back to the residual odometer gives a stabilizing bound for $H$, and a second application of least action gives
\[
                 u_H=u_{\rm per}+u_{b+\sigma}.
\]
By Proposition~\ref{prop:source} the second summand is $C_b(g)$ with $g=u_{b+\sigma}\mathbf1_{D_\sigma}$. If $D_\sigma$ is nonempty, the largest source count bounds this summand, and if $D_\sigma$ is empty the summand vanishes. The first summand is periodic and hence bounded.

Adding the periodic field $u_{\rm per}$ to $C_b(g)$ preserves the cone description, the eventual periods on strip ends and the Presburger definability given by Theorem~\ref{thm:layers}. Corollary~\ref{cor:physical-phases} identifies the final heights on the same regions, completing the proof of~\textup{(ii)} whenever one site has finite count. The two alternatives exclude one another.
\end{proof}

\begin{proof}[Proof of Corollary~\ref{thm:vertex}]
We run two searches in parallel, one for a legal play in which $q$ topples $a$ times and one for a stabilizing bound that precludes such a play. The first enumerates finite legal plays and answers yes as soon as it finds a witness. The second enumerates finite lists of Presburger subsets of $\Z^2$ and, for each list, takes $F$ to be the sum of its indicators and tests whether $F(q)<a$ and $H+\Delta F\le3$ everywhere. Each test terminates because it is a Presburger sentence, and if a list passes, least action gives the answer no.

Whenever $q$ reaches its threshold, a finite legal play witnesses this and the first search terminates. Otherwise the odometer is bounded and Presburger definable by Theorem~\ref{thm:dichotomy}, so its nonempty superlevel sets form a finite list that passes the second test. For the zero odometer this list is empty.

If $u_H(q)$ is finite, the first threshold at which the answer is no is $u_H(q)+1$. In case \textup{(ii)} we can find the counts in this way at $q$ and its four neighbours, which determines the final height at $q$. The zero-site criterion below gives the semidecision.
\end{proof}

\begin{proposition}[A site that never topples]\label{prop:zero-site}
For $H=b+\sigma$ as in Proposition~\ref{prop:source}, the odometer is finite at every site if and only if some site never topples. For the inputs of Corollary~\ref{thm:vertex}, pointwise stabilization is semidecidable.
\end{proposition}
\begin{proof}
We use Cairns's zero-site criterion on a connected undirected graph~\cite[Appendix~A.3, Lemma~10]{CairnsVtwo}. If one site never topples, the neighbour argument in Proposition~\ref{prop:source} gives finiteness at every site. Conversely, if $u_H$ is pointwise finite and every site has toppled, then $u_H-1$ is a smaller nonnegative stabilizing bound with the same Laplacian, contrary to the leastness in Lemma~\ref{lem:least}. Hence some site has count zero. This equivalence also holds before the torus reduction, since the argument uses only connectedness and least action. We enumerate the vertices and apply the decision of Corollary~\ref{thm:vertex} at threshold one until we find a site that never topples, which certifies pointwise stabilization. On the constant table of height three a single added grain makes every site topple along a finite path from the origin, so the criterion gives infinitely many topplings at every site. In the line example every site off the source row stays silent although the row contains infinitely many topplings in total.
\end{proof}

\section{Binary growth and finite forts}\label{sec:binary}

When the count at each site can increase only once, it suffices to record which sites have entered. To determine which sites enter inside an occupied circuit, we shall ask what can keep a finite set of sites vacant even after its surroundings have filled.

For an integer table $c\le3$ and a set of seeds $S\subseteq\Z^2$, begin with $S$ occupied and adjoin a site $x$ as soon as at least $4-c(x)$ members of $N(x)$ are occupied. Write $\mathcal B_c(S)$ for the resulting \emph{binary closure}. A set is closed if the rule admits no further addition. The union of the parallel stages is closed, since at each site all of its neighbours that eventually enter are present by some finite stage. Every closed set containing $S$ contains each stage, so their union is the least such set. Even with infinitely many seeds, each occupied site enters at a finite stage and has a finite derivation.

For an occupied set $A$ the inequality $c+\Delta\mathbf1_A\le3$ holds at every occupied site since $c\le3$. At a vacant site the inequality holds precisely when there are too few occupied neighbours for the site to enter. Thus on a stable table $b$ with finite $S$ we have
\[
               C_b(\mathbf1_S)=\mathbf1_{\mathcal B_b(S)}.
\]
Indeed, the constant one bounds the least count, so that count is binary. A single seed at the origin stays a singleton at constant height two, while at height three the same seed occupies the plane.

A \emph{fort} is a nonempty set $\Phi$ in which each $x\in\Phi$ has at least $c(x)+1$ neighbours in $\Phi$. The complement is closed, so if $\Phi$ misses the seeds, none of its sites can be the first to enter. Write $J(c)$ for the union of the finite forts and $U(c)=\Z^2\setminus J(c)$. On the line background two adjacent zero sites protect one another, while a fort meeting a height-three row must contain the whole row. Indeed, a height-three site in a fort requires all four of its neighbours, so $U(c)$ consists exactly of the height-three rows. The finite pockets of zero sites in the mesh of Figure~\ref{fig:mesh} are forts, since even a corner has another zero neighbour. A fort meeting the connected height-three mesh would have to contain the whole mesh. At constant height two or three, a site maximizing the sum of its coordinates in a finite nonempty set has at most two neighbours in the set. This is too few for a fort, so every site belongs to $U(c)$.

If $c$ is periodic, both $J(c)$ and $U(c)$ are periodic. Choose a finite protecting fort through one representative of each residue in $J(c)$. Translates of these finitely many forts then protect every such site within a uniform finite radius. For finite $S$ all sufficiently distant translates avoid $S$, so $\mathcal B_c(S)\cap J(c)$ is finite. Inside a simple occupied lattice circuit, every site that stays vacant belongs to a finite vacant component, since a nearest-neighbour path cannot leave the interior without visiting the circuit. Each vacant site has at least $c(x)+1$ vacant neighbours in its own component, so the component is a finite fort. It follows that every site of $U(c)$ strictly inside the circuit is occupied.

\begin{lemma}[Stability of the next periodic table]\label{lem:phase}
If $c:\Z^2\to\{0,1,2,3\}$ is periodic, then $c+\Delta\mathbf1_{U(c)}$ is again a stable nonnegative periodic table.
\end{lemma}
\begin{proof}
At $x\in J(c)$ a fort through $x$ supplies at least $c(x)+1$ neighbours in $J(c)$, leaving at most $3-c(x)$ neighbours in $U(c)$. Their number is exactly $\Delta\mathbf1_{U(c)}(x)$, so the new height lies between $c(x)$ and three.

At $x\in U(c)$ suppose there were at least $c(x)+1$ neighbours in $J(c)$. Choose a finite fort through each of these neighbours and adjoin $x$ to their union. Every old site retains its fort neighbours and the chosen neighbours meet the quota at $x$, so the union with the added site is a finite fort, contrary to $x\in U(c)$. There are therefore at most $c(x)$ such neighbours, and subtracting their number from $c(x)$ gives a new height between zero and $c(x)$. All the quantities involved are periodic.
\end{proof}

Beginning at $p_0=0$ we may therefore define
\begin{equation}
 c_i=b+\Delta p_i,\qquad U_i=U(c_i),\qquad
 p_{i+1}=p_i+\mathbf1_{U_i}.
 \label{eq:phases}
\end{equation}
These tables depend only on $b$. In each constant example $U_i=\Z^2$ at every stage, so $p_i=i$ and $c_i=b$. For the line background $p_1$ is the indicator of the height-three rows, and the four row heights of $c_1$, starting with a formerly high row, are $1,1,0,1$. Since each corner of a unit lattice square has two neighbours in the square, its four corners form a fort for $c_1$, and hence $U_1$ is empty. Section~\ref{sec:layers} determines how the tables in \eqref{eq:phases} enter the field produced by an actual set of prescribed counts.

\begin{proposition}[Deciding finite-fort membership]\label{prop:finite-forts}
Given a stable doubly periodic table $c$, one can decide which residues belong to $J(c)$ and find a finite protecting fort through a representative of each such residue. In particular, from $b$ and $i$ one can compute the tables $p_i,c_i$ in \eqref{eq:phases}.
\end{proposition}
\begin{proof}
To test whether a given site $x_0$ lies in a finite fort, we consider a walk in which one player, at site $x$, offers $c(x)+1$ distinct neighbours and the other chooses the next step from the offer. The first player seeks to keep every possible walk from $x_0$ in a common finite box. A finite fort containing $x_0$ supplies a strategy by providing the neighbours to offer at each step, and conversely the sites reachable under any such strategy form a finite fort. We decide whether the first player has such a strategy by recording the walk on the period cell and keeping track of its displacement.

At residue $\alpha$ the first player offers $c(\alpha)+1$ distinct outgoing physical incidences. At an intermediate vertex the second player chooses one of the offered incidences and moves to its endpoint, so we must keep distinct physical steps available even when they lead to the same residue. Choosing the list has weight zero, while taking the physical step $e=(d_x,d_y)$ has the four-dimensional integer weight
\[
                       (d_x,-d_x,d_y,-d_y).
\]
If needed, we keep the moves distinct by subdividing incidences with their own deterministic vertices and a zero-weight step. There is always a legal move, and the first player must choose one nonnegative integer credit vector and a strategy that keeps every coordinate of credit plus cumulative weight nonnegative along every play.

For a physical history ending at $x$, the four cumulative weights are the two coordinates of $x-x_0$ and their negatives, in the indicated order. Since each displacement occurs with both signs, one credit vector works for a strategy precisely when all positions reached on all its plays lie in a common box. If a finite fort contains $x_0$, the history determines the current physical site and the first player can offer neighbours within the fort that support the site. Every play then stays in the fort, so a sufficiently large credit vector works.

Conversely, given a winning credit vector and strategy, collect the physical sites reached at the original residue vertices over all consistent finite histories. The reachable sites lie in a common box and hence form a finite set containing $x_0$. For each site in the set, choose a history ending there and consider the neighbours offered by the strategy after that history. There are as many distinct physical neighbours as the quota requires, and all of them belong to the set because the second player may choose any one of them. Thus the finite set satisfies the fort condition at each of its sites.

Chatterjee, Doyen, Henzinger and Raskin~\cite[Theorem~9]{CDHR} decide the unknown-initial-credit problem for finite two-player graphs with integer vector weights. One credit vector and one strategy must work at every prefix against every opposing strategy, so our four signed coordinates bound displacement in a common box. The fort strategy uses only finite memory, since it records the current site in the chosen fort. More generally finite memory suffices for the first player by \cite[Lemma~3]{CDHR}. The journal formulation gives finite-memory determinacy and the unknown-credit decision in \cite[Theorems~2--3]{VCDHR}. We apply the decision at each residue and, whenever the answer is positive, find a fort by enumerating finite sets containing the representative and testing their neighbour quotas. Formula~\eqref{eq:phases} and Lemma~\ref{lem:phase} then give each requested periodic table by finite iteration.
\end{proof}

\begin{corollary}[Periodicity and drift of the count tables]\label{cor:phase-drift}
Fix a period lattice $\Lambda$ of $b$ and put $N=[\Z^2:\Lambda]$.
One can compute integers $a\ge0$, $T\ge1$ and $0\le r\le T$, with
$a+T\le4^N$, such that for every $i\ge a$ and $x\in\Z^2$,
\[
       c_{i+T}=c_i,\qquad p_{i+T}(x)=p_i(x)+r.
\]
\end{corollary}
\begin{proof}
Every period of $c$ is a period of $U(c)$, since translation carries
finite forts to finite forts. By Lemma~\ref{lem:phase} each $c_i$ is therefore one
of the $4^N$ stable tables on $\Z^2/\Lambda$.
Use Proposition~\ref{prop:finite-forts} to iterate
\eqref{eq:phases} up to the first repetition, say $c_{a+T}=c_a$.
The update depends only on the current table, so $c_{i+T}=c_i$ and
$U_{i+T}=U_i$ for every $i\ge a$.

Set $d=p_{a+T}-p_a$. Since $\Delta d=c_{a+T}-c_a=0$, this difference is harmonic on the connected finite torus and hence constant by the maximum principle. Its value $r$ lies between zero and $T$ because it is the sum of $T$ indicator functions. As the increments repeat from stage $a$ onward, increasing $i$ by one leaves $p_{i+T}-p_i$ unchanged, and the same constant $r$ works for every $i\ge a$.
\end{proof}

For $i=a+j+nT$ with $0\le j<T$ and $n\ge0$, the formula reads
$p_i(x)=p_{a+j}(x)+nr$. Thus the finitely many tables before the
first repetition give an effective Presburger description of $p_i(x)$
jointly in $i$ and $x$. Which indices occur on the cones of $C_b(g)$ depends also on the
prescribed counts $g$.

\begin{lemma}[Replay across a cut]\label{lem:local-replay}
Let $A$ be the least binary closure of a seed set $S$, and let
$D\subseteq\Z^2$. Suppose that $H$ is closed under the same rule at
the sites of $A\cap D$. If $H$ contains $S\cap D$ and every site of
$A\setminus D$ adjacent to $A\cap D$, then $A\cap D\subseteq H$.
\end{lemma}
\begin{proof}
Take a finite activation history of a site in $A\cap D$ and retain its
events in $D$, in their original order. Whenever a retained event needs
a neighbour outside $D$, that neighbour is one of the occupied contacts
across the cut and already belongs to $H$. Each required neighbour
inside $D$ is a retained seed or an earlier event, so induction and
closedness place every retained site in $H$. This uses only the finite
history of the chosen site, even when $S$ is infinite.
\end{proof}

In particular, in the original medium we may prescribe just the retained
seeds and the occupied contacts. Their closure lies in $A$ by leastness
and agrees with $A$ throughout $D$ by the lemma.

\section{Circuits, treewidth and walls}\label{sec:binary-geometry}

Let $b$ be a stable table on the square lattice with full-rank period lattice $\Lambda$,
and write $A=\mathcal B_b(S)$ for the binary closure of a finite set $S$. Each occupied
site has a finite activation history in which we can follow earlier occupied neighbours
back to a seed, so every component of $A$ meets $S$. A
\emph{wall} for $b$ is an infinite connected closed set contained in a
finite-width rational strip and invariant under a nonzero period of $b$
parallel to the strip.

When $A$ is infinite, we seek a nonempty finite pattern
$P\subseteq A$ and a nonzero period $t$ for which $\mathcal B_b(P)$
contains $P+t$.
A large occupied circuit can surround a translated copy of the boundary data of the
initial avalanche, whereas in the absence of large circuits small separators cut off the
distant parts of the avalanche and reveal a pattern that reproduces.

\subsection{Plane graphs and periodic components}

We measure all lattice diameters in this section in the maximum norm. A tree
decomposition of a graph is a family of vertex bags indexed by a tree, with each vertex
occurring in a nonempty connected set of bags and the two ends of each edge occurring
together in some bag. Its width is the supremum of the bag sizes minus one, and for an
infinite graph we take its treewidth to be the supremum of the treewidths of its finite
subgraphs.

\begin{lemma}[Bags of bounded lattice diameter]\label{lem:bags}
Let $r\ge1$. If the bounded complementary domain of no
simple cycle of a finite square-lattice graph $G_0$ contains a closed
square of radius $r$ with lattice centre, then $G_0$ has a tree decomposition with
all bag diameters at most $d(r)=4r+11$ in the ambient lattice. In
particular its treewidth is at most $(2d(r)+1)^2-1$.
\end{lemma}
\begin{proof}
Suppose first that $G_0$ is connected and has at least one edge, and consider its usual
plane embedding. We fill its bounded faces with the unit lattice squares in their
closures, including all sides and vertices, to obtain $G_{\rm fill}$. Adding one short
diagonal in each such square then gives $G_\triangle$. Both operations retain the edges
of $G_0$, and the outer facial walk of $G_\triangle$ uses only edges of $G_0$, though it
may visit a cut vertex repeatedly or traverse a bridge in both directions.

We claim that every vertex $x$ of $G_\triangle$ is at distance at most
$r+2$ from some vertex of this walk.
Otherwise $x$ lies strictly inside the filled region and the entire closed
square of radius $r$ about $x$ misses the walk.
To compute the index of the outer walk about $x$, orient the boundaries of the filled
triangles consistently and sum them. The inner edges cancel in pairs, leaving the outer
boundary with zero contribution from each doubled bridge. We may therefore evaluate the
index at a nearby point in the same component of the walk complement as $x$, choosing it
in the interior of a triangle. Exactly one triangle contains this point, so the index of
the outer walk has absolute value one.
Splitting the walk at its repeated vertices writes it as a sum of simple
cycles and immediate edge reversals, so some simple cycle of $G_0$ has
nonzero index about $x$.
Its trace misses the whole square of radius $r$, and by connectedness the
square lies in the cycle's interior, contrary to the hypothesis.

Join $x$ by a shortest axial lattice path to an outer-walk vertex at distance
at most $r+2$ in the maximum norm, stopping on the first visit to the walk.
The part we retain has length at most $2r+4$ and belongs to $G_{\rm fill}$,
since it could leave the filled region only by meeting the boundary.
A vertex already on the walk needs no such path.

Place an apex $\ast$ in the outer face and join it by a spoke to every boundary
occurrence in cyclic order. The resulting sphere map is triangular, with parallel spokes
allowed when a boundary vertex occurs more than once, as happens when we use the
incidences on the two sides of an outer bridge. In a breadth-first spanning tree $T$
from $\ast$, the axial paths constructed above give a bound of $2r+5$ on the length of
every root path.

We use the tree--cotree construction of the bags, following
\cite[Lemma~4]{Eppstein} and \cite{DMW}.
In the dual map the duals of the edges outside $T$ form a tree, since
contracting $T$ leaves a connected one-vertex sphere map whose dual is
connected and has one fewer edge than vertices by Euler's formula.
The bag of each triangular face is the union of the paths in $T$ from its
three corners to $\ast$, so that each primal edge has both ends in the bag of
an incident face.
For a vertex $v$, the faces whose bags contain $v$ are precisely those incident with the
descendant subtree $T_v$. To see that they form a connected set in the dual tree,
contract the edges of $T_v$ and read the incident faces in cyclic order around the
contracted vertex. The dual of the intervening incidence joins each pair of consecutive
faces, with one possible exception at the parent edge of $v$, the only uncontracted tree
edge incident there. Removing this one adjacency leaves the faces connected, even if a
face repeats or two edges are parallel. For $v=\ast$ all faces occur.

We now delete the apex from the bags and restrict them to $\operatorname{Vert}(G_0)$.
Each vertex remaining in a face bag lies on a root path from a nonapex corner of that
face. The subpath from the vertex to that corner therefore avoids the apex, has length
at most $2r+5$ and uses only edges of maximum-norm length one.
Since two nonapex corners of the same face are at distance at most one, even
in an apex triangle, the diameter of a restricted bag is at most $2(2r+5)+1$.
We give each singleton component a singleton bag and join the decomposition
trees of the distinct components.
\end{proof}

For a $\Lambda$-periodic set of sites, consider its physical
nearest-neighbour graph modulo $\Lambda$, retaining distinct physical
incidences when the quotient identifies endpoints.
Fix an anchor in a lifted connected component. The displacements of the quotient closed
walks based at its residue form a subgroup $\Lambda'\le\Lambda$, which is precisely the
period stabilizer of the component. Indeed, lifting such a walk joins the anchor to its
period translate, and conversely a translate of the anchor in the component can be
joined to it by a finite path. Now choose a path from the anchor's residue to each
vertex type in the quotient component. The sites of that type in the lifted component
form one coset of $\Lambda'$, since concatenating anchor loops with the chosen path
reaches the whole coset, while comparing any other path with the reverse of the chosen
one gives the opposite inclusion.
In rank zero every lifted component of that type is finite, and the
finiteness of the quotient graph gives a common size bound.

\begin{lemma}[A periodic path in a rank-one component]\label{lem:rank-one}
A lifted component with $\operatorname{rank}\Lambda'=1$ lies in a
strip of finite width parallel to $\Lambda'$. It contains a proper
simple double ray invariant under a nonzero element of $\Lambda'$.
Two disjoint rank-one components of a periodic lattice set have
parallel strip directions.
\end{lemma}
\begin{proof}
The finite coset description puts the component in a strip. To find the double ray,
split a quotient closed walk of nonzero displacement at its repeated vertices.
Displacements add under this splitting, so some simple quotient cycle has nonzero
displacement $t$. Lift that cycle in the given component, first following a path from
the anchor to its starting type if necessary, and repeat the lift by translations by $t$
in both directions. The resulting double ray is simple because positions within a single
cycle have distinct vertex types, while corresponding positions in distinct periods
differ by a nonzero multiple of $t$. For short quotient loops we can distinguish the
incidences or first enlarge the period cell. The ray is proper because the translates of
its finite fundamental path go arbitrarily far in both directions.

In the cylinder modulo the ray's own period $t$, its projection is an
essential simple closed curve and separates the two transverse ends.
A path in the plane joining the two sufficiently distant transverse
halfplanes must meet the ray, since otherwise its projection would avoid this
curve, whose full preimage is the ray itself.
A proper periodic ray in a nonparallel direction has its tails in these opposite
halfplanes and must therefore meet the first ray. Since two physical lattice paths that
meet share a lattice vertex, the strip directions of disjoint rank-one components must
be parallel.
\end{proof}

\begin{lemma}[Circuits in a rank-two component]\label{lem:rank-two}
A lifted component with $\operatorname{rank}\Lambda'=2$ contains a
simple circuit enclosing any prescribed bounded square. It contains
finite subgraphs of arbitrarily large treewidth.
\end{lemma}
\begin{proof}
Fix an anchor $z$ and independent $t_1,t_2\in\Lambda'$, and for each $t_i$ choose a path
in the component from $z$ to $z+t_i$. Its successive period translates form a doubly
infinite walk within bounded distance of the line through $z$ in direction $t_i$.

Follow the four sides of the period parallelogram with corners
$z\pm n_{\rm step}t_1\pm n_{\rm step}t_2$ by translated copies of the
two paths, using their reversals where appropriate. A homotopy on each copy of the
fundamental path deforms the corresponding side of the closed walk to its straight
segment, with endpoints fixed, in a tube whose radius is independent of $n_{\rm step}$.
For large $n_{\rm step}$ the parallelogram contains the prescribed square and the tubes
miss it, so the walk has index one up to sign about every point of the square. On
splitting the walk at repeated vertices, we obtain a simple constituent with nonzero
index about one point of the square. Its index is then nonzero throughout the square,
since the square is connected and disjoint from the trace.

For the treewidth assertion, translate the $t_1$-walk by $n_{\rm path}$
sufficiently separated multiples of $t_2$ and the $t_2$-walk by $n_{\rm path}$ sufficiently separated multiples of $t_1$.
Walks in the same family lie in disjoint strips, while walks from opposite
families meet at their common period anchor.
Truncate each walk to a finite connected segment retaining all these anchors. The union
of any two segments from opposite families is connected, and any two such unions meet.
Now take a tree decomposition of the finite union of all the segments. Since the bags
meeting a connected subgraph form a subtree, the finite Helly property for subtrees
gives a single bag meeting every union of two segments from opposite families. If this
bag missed a segment from each family, it would miss their union, so it meets all the
pairwise disjoint segments of one family. It thus contains at least $n_{\rm path}$
vertices, giving treewidth at least $n_{\rm path}-1$.
\end{proof}

\subsection{Separators and reproduction}

\begin{lemma}[Chordal completion and separator cliques]\label{lem:chordal-shadows}
Suppose a lattice graph has an exhaustion by finite induced graphs
admitting tree decompositions of ambient bag diameter at most $d$. It
has a locally finite chordal completion $G$ on the same vertex set,
in which every added edge has ambient length at most $d$. The same
conclusion applies directly to a single finite graph with such a
decomposition. Root a component of $G$ at $o$ and let $B_i^G(o)$ be
its intrinsic ball of radius $i$. For every component $Y$ of that
rooted component outside $B_i^G(o)$, its set
\[
        P(Y)=N_G(Y)\cap B_i^G(o)
\]
is a nonempty clique in layer $i$, also when $i=0$. Its lattice
diameter is at most $\max(d,1)$.
\end{lemma}
\begin{proof}
We complete each bag of a finite graph to a clique, so two vertices are
adjacent exactly when their subtrees of bags meet.
Root the decomposition tree and, among the remaining subtrees, choose one
whose vertex nearest the root is deepest.
Every remaining subtree meeting the chosen one contains that vertex by
uniqueness of paths in the tree, so the remaining neighbours of the chosen
subtree form a clique.
Eliminating subtrees in this order rules out induced cycles of length at least four,
while the diameter bound on the bags gives every added edge ambient length at most $d$.
In the case of an infinite exhaustion, take a diagonal subsequence of finite completions
along which each possible pair of vertices eventually has a fixed edge status. The limit
retains all original edges, and any induced cycle of length at least four in the limit
would already be induced in all sufficiently late completions, since it has only
finitely many vertices. Thus the limiting graph is chordal, and the bound on its edge
lengths makes it locally finite.

Every path from $o$ to $Y$ first enters $Y$ from layer $i$, so $P(Y)$ is nonempty and
lies in that layer. For $i=0$ it is the singleton $\{o\}$. Otherwise suppose $x_1,x_2\in
P(Y)$ are nonadjacent. Since $Y$ is connected, we can choose a shortest path between
them with interior in $Y$, and a shortest path between them with interior in
$B_{i-1}^G(o)$ also exists, since both vertices have shortest paths towards $o$. Each
path is induced in its own vertex set, and no edge can join their interiors, since these
lie in layers at least $i+1$ and at most $i-1$, respectively. The two paths would
therefore form a chordless cycle of length at least four, proving that the separator is
a clique and hence has the asserted ambient diameter bound.
\end{proof}

\begin{proposition}[Decomposition into reproducing seeds]\label{thm:binary}
Let $b$ be a stable doubly periodic table with period lattice $\Lambda$,
let $S$ be finite, and put $A=\mathcal B_b(S)$. There are a finite set
$F\subseteq A$ and finitely many nonempty finite seeds $P_i\subseteq A$
with nonzero periods $t_i\in\Lambda$ such that
\[
       A=F\cup\bigcup_{i=1}^{m}\mathcal B_b(P_i),
       \qquad P_i+t_i\subseteq\mathcal B_b(P_i)\quad(1\le i\le m).
\]
For finite $A$ we may take $m=0$. In particular, every infinite
closure contains a finite seed that reproduces a nonzero period translate.
\end{proposition}
\begin{proof}
If $A$ is finite, take $F=A$. Henceforth suppose that $A$ is infinite.
Recall that $A\cap J(b)$ is finite because the finite protecting forts
disjoint from $S$ remain vacant. Moreover, every $U(b)$-site encircled
by a simple circuit in $A$ belongs to $A$, since a vacant component
inside the circuit would itself be a finite fort.

\noindent\textit{Step 1. A seed on a square boundary.}\enspace
Suppose the occupied graph has unbounded treewidth. By
Lemma~\ref{lem:bags} an occupied circuit encloses a square of any
prescribed radius. First fix a lattice square $\Box_{\rm cut}$ with
$S\cup(A\cap J(b))$ in its strict interior, and put
\[
        P=A\cap\partial\Box_{\rm cut},\qquad A_P=\mathcal B_b(P).
\]
Since $A$ is closed, $A_P\subseteq A$. In the exterior of the square
there are no seeds from $S$, and every occupied contact across the cut
lies in $P$. By Lemma~\ref{lem:local-replay}, $A$ and $A_P$ agree
throughout the exterior. An infinite occupied component contains an
exterior site whose path to a seed crosses the boundary, so $P$ is
nonempty. Its sites belong to $U(b)$ by the choice of the square.

Now choose an occupied circuit enclosing a square large enough to
contain a period translate $P+t$ disjoint from $\Box_{\rm cut}$.
Indeed, as the side length increases, the period vectors placing $P$
in the enclosed square grow arbitrarily numerous, uniformly in the
position of that square, whereas only finitely many vectors translate
$P$ to meet $\Box_{\rm cut}$. The sites of $P+t$ belong to $U(b)$ and
lie inside the circuit, hence they are occupied. They lie in the
exterior, where $A$ agrees with $A_P$, so $P+t\subseteq A_P$.
The asserted decomposition follows with this one seed and
$F=A\cap\Box_{\rm cut}$.

\noindent\textit{Step 2. Small separators.}\enspace
When the occupied graph has treewidth bounded by $\kappa$, we first bound the inradii of
its circuits. A square perimeter has treewidth two however large the square, but an
occupied circuit has the additional property that every $U(b)$-site it encloses is
occupied. If $U(b)$ has a rank-two component, Lemma~\ref{lem:rank-two} supplies a finite
patch of treewidth greater than $\kappa$, so a sufficiently large enclosed square would
contain a period translate of the patch. This translate would lie in the occupied graph,
contrary to its treewidth bound.

If $U(b)$ has no rank-two component, follow an occupied path from any
site of $A\cap U(b)$ to a seed. Its component in $U(b)$ either contains
that seed or meets a neighbour of the first site on the path in
$A\cap J(b)$. Thus only finitely many components of $U(b)$ meet $A$.
Since $A$ is infinite and $A\cap J(b)$ is finite, at least one of these
components is infinite. Lemma~\ref{lem:rank-one} puts the rank-one
components among them in parallel strips, so a single strip contains
all of them, the finite components in the list, and $A\cap J(b)$.
Once again the circuit inradii are bounded.

Choose an integer $r\ge1$ larger than these inradii. The two constants
that determine how far we must search for a repeated separator are
\[
 \begin{aligned}
    d&=d(r)=4r+11,\\
    N_{\rm pat}&=\#\bigl(\{Q\subseteq\Z^2:0<|Q|<\infty,\
                             \operatorname{diam}_\infty Q\le d\}/\Lambda\bigr).
 \end{aligned}
\]
Here the quotient is by period translations. Its size is finite because an anchored set of diameter
at most $d$ fits in a finite square and its anchor has only finitely
many residues. Lemmas~\ref{lem:bags} and~\ref{lem:chordal-shadows}
give a locally finite chordal completion $G$ of the occupied graph
with edge lengths at most $d$. Every component of $G$ contains a seed,
so there are finitely many. For each component $G_o$ choose a root $o$ and set
\[
   i_{\rm seed}=\max_{s\in S\cap V(G_o)}d_G(o,s),
   \qquad i_{\rm cut}=i_{\rm seed}+N_{\rm pat}+1.
\]
For $i\ge i_{\rm seed}$ let $Y$ be a component outside the intrinsic
ball $B_i^G(o)$. Its neighbours in the ball form a clique $P(Y)$ in
layer $i$. There is no seed in $Y$, and each occupied lattice neighbour
across its boundary belongs to $P(Y)$ because $G$ contains the original
lattice edges on $A$. Lemma~\ref{lem:local-replay} and the closedness of
$A$ therefore give
\[
             Y\subseteq\mathcal B_b(P(Y))\subseteq A .
\]

\noindent\textit{Step 3. A repeated shadow.}\enspace
For a component outside $B_{i_{\rm cut}}^G(o)$, take its successive
containing components at levels $i_{\rm seed},\ldots,
i_{\rm seed}+N_{\rm pat}$. Two of their $N_{\rm pat}+1$ separator
cliques are translates $P$ and $P+t$ by a period $t\in\Lambda$,
in order of increasing level. Their distance layers are distinct, so
$t\ne0$. Each vertex of $P+t$ is outside the earlier ball and touches
the later component. It therefore belongs to the earlier component,
which lies in $\mathcal B_b(P)$ by Step~2. Thus $P$ reproduces, and
its closure contains the chosen component outside the cut ball.

For each root the cut ball is finite and has only finitely many
incident edges. We may therefore take $F$ to be the union of these
balls and choose one reproducing seed for each of their finitely many
exterior components. This covers $A$, and each seed closure is
contained in $A$, as required.
\end{proof}

\begin{corollary}[Finiteness of one wave]\label{cor:binary-finite}
For a stable doubly periodic table $b$ and a finite set $S$, one can
decide whether $\mathcal B_b(S)$ is finite.
\end{corollary}
\begin{proof}
Run the finite stages of the closure, checking at each stage whether any neighbouring
site can enter. Every finite closure is reached in this way and is recognized as soon as
a stage is fixed. At the same time enumerate nonempty finite sets $P$, nonzero period
vectors $t\in\Lambda$ and finite derivations witnessing both $P\subseteq\mathcal B_b(S)$
and $P+t\subseteq\mathcal B_b(P)$, which exist for every infinite closure by
Proposition~\ref{thm:binary}.
Conversely, periodicity and monotonicity give $P+nt\subseteq\mathcal B_b(S)$
for all $n\ge0$, and since $P$ is nonempty and $t\ne0$, these translates have
infinite union.
Exactly one of the
two searches succeeds.
\end{proof}
The decision applies to a single binary wave on a periodic table.
In an ordinary pile the rule for later waves can change at infinitely many
sites, so deciding whether the total number of topplings is finite is a
separate question.

\begin{proposition}[Wall extraction and confinement]\label{thm:wall}
If $\mathcal B_b(S)$ is infinite and has bounded treewidth for some
finite $S$, then $b$ has a wall. If $b$ has a wall, every
least count field $C_b(g)$ from finitely supported nonnegative pins is
supported in a finite-width strip parallel to that wall.
\end{proposition}
\begin{proof}
The reproduction assertion of Proposition~\ref{thm:binary} gives a nonempty finite $P$ with
$P+t\subseteq A_P=\mathcal B_b(P)\subseteq\mathcal B_b(S)$ and
$t\in\Lambda\setminus\{0\}$.
Translation invariance gives $A_P+t\subseteq A_P$, so $A_P$ contains $P+nt$
for every $n\ge0$ and is infinite.
Its two-sided saturation
\[
 A_P^{\leftrightarrow}=\bigcup_{n\ge0}(A_P-nt)=A_P+\mathbb Zt
\]
is an increasing union of closed sets and is therefore closed, since a site with enough
neighbours in the union already has all these finitely many neighbours together at one
stage. Applying minimality to each translate shows that the saturation is the closure of
the full family of translates $P+nt$, $n\in\mathbb Z$. Every finite subgraph of the
saturation has a translate in $A_P$, so its treewidth is bounded by that of $\mathcal
B_b(S)$.

Write $\widehat A=A_P^{\leftrightarrow}$ and $t=\nu\xi$, where $\xi$ is
primitive and $\nu>0$. Complete $\xi$ to an integral basis $(\xi,\zeta)$,
write $y(x)$ for the $\zeta$-coordinate of $x$, and let $m$ be the largest
absolute change in $y$ across a nearest-neighbour edge. For each integer
$h>\max_{p\in P}y(p)$, take the occupied sites of the transverse slab
\[
 S_h=\widehat A\cap\{h\le y<h+m\},\qquad D_h=\mathcal B_b(S_h).
\]
The slab determines the closure above it, giving
\[
 \widehat A\cap\{y\ge h+m\}=D_h\cap\{y\ge h+m\}.
\]
Indeed, every seed in $P+\mathbb Zt$ lies below the slab. An edge changes
$y$ by at most $m$, so every occupied contact on the lower side of the
cut $\{y\ge h+m\}$ belongs to $S_h$. Lemma~\ref{lem:local-replay}
therefore gives the inclusion in $D_h$, and the reverse inclusion
follows from $S_h\subseteq\widehat A$ and closedness of $\widehat A$.

At each transverse level there are just $\nu$ sites modulo $t$, so the
patterns $S_h-h\zeta$ have at most $2^{m\nu}$ possibilities on the
quotient. Choose $q>0$ with $q\zeta\in\Lambda$ and record also $h\bmod q$.
Two levels $h_1<h_2$ have the same record. The vector
$t_{\rm tr}=(h_2-h_1)\zeta$ belongs to $\Lambda$ and carries $S_{h_1}$
to $S_{h_2}$, hence also $D_{h_1}$ to $D_{h_2}$. By the slab identity,
$x\in\widehat A$ if and only if $x+t_{\rm tr}\in\widehat A$ whenever
$y(x)\ge h_1+m$. Applying the same argument to $-y$ gives a transverse
period on the other end as well.
Beyond a strip the saturation therefore agrees on each end with a doubly periodic set on
the full lattice. Each of these sets is closed for $b$ because a common period
translation of the set and $b$ moves any given stencil far enough into the end of
agreement.
Neither periodic set has a rank-two component, since Lemma~\ref{lem:rank-two}
would give finite subgraphs of arbitrarily large treewidth whose translates
would lie in the saturation.

Suppose the saturation reaches arbitrarily far in one transverse direction. Every site
in the saturation has a finite occupied path to a seed in $P+\mathbb Zt$, which lies in
the central strip. If the periodic set on that end had only rank-zero components, their
diameters would be uniformly bounded, and a path from sufficiently deep in the end to
the central strip would have to leave its own periodic component while still in the
region of agreement. Hence the periodic set has a rank-one component.
Each connected component of a closed occupied set is closed, since sites in
other occupied components have no neighbour in it and outside the whole set
the occupied neighbour count only decreases.
By
Lemma~\ref{lem:rank-one} the rank-one component is a wall, taking its
stabilizing period in the common period lattice of the set and $b$.

If instead the saturation stays in a strip, its quotient modulo $t$ is finite. Since
$A_P$ is infinite and each of its components contains one of the finitely many sites of
$P$, the saturation has an infinite component. By the same coset description, applied
now in the strip, this component has a rank-one stabilizer in $\mathbb Zt$. It is closed
and hence is again a wall.

For the converse take a wall $\Gamma$ and apply the rank-one construction to its finite
quotient by a longitudinal period to obtain a proper periodic simple double ray
$\gamma\subseteq\Gamma$. Adjoin to $\Gamma$ all sites strictly on one chosen side of
$\gamma$. A lattice edge from a site left outside cannot reach the other open side
without meeting the ray, so all its occupied neighbours already belonged to $\Gamma$.
The site therefore still has too few occupied neighbours to enter, and each choice of
side gives a closed front whose transition region lies in a finite-width strip, with all
sites occupied sufficiently far on one side and all sites vacant sufficiently far on the
other.

For $k=\max g>0$, take $k$ transverse period translates of the first front, placing them
far enough apart that no nearest-neighbour stencil meets two transition regions and far
enough to one side that all the pins lie on their common occupied side. For the sum
$F_{\rm stack}$ of their indicators, the Laplacian at each site is therefore that of at
most one nonconstant front. Since each front indicator satisfies the height inequality,
$b+\Delta F_{\rm stack}\le3$, and the placement of the pins gives $F_{\rm stack}\ge g$.
Construct the oppositely oriented stack in the same way.
At a site where the pointwise minimum attains the value of one stack, its
neighbours have values no larger than those of that stack, so the minimum is
admissible for $(b,g)$.
It vanishes outside a finite-width strip parallel to the wall, and leastness
gives the same confinement for $C_b(g)$.
For $k=0$ the least count is identically zero.
\end{proof}

\begin{corollary}[Definability and membership for one wave]\label{cor:binary-definable}
For a stable doubly periodic table $b$ and a finite seed $S$, the
closure $\mathcal B_b(S)$ is Presburger definable. Membership is
uniformly decidable from $b$, $S$ and the specified site.
\end{corollary}
\begin{proof}
In the decomposition of Proposition~\ref{thm:binary}, each $P_i$
reproduces a nonzero translate by a period of $b$, so
Proposition~\ref{thm:translate} gives a Presburger description of
$\mathcal B_b(P_i)$. A finite set is definable, and a finite union of
definable sets is definable, which proves the first assertion.

To decide membership at a site $x$, dovetail a search for a finite
activation history reaching $x$ with a search for a Presburger set
that contains $S$, is closed for $b$ and omits $x$. All three
conditions on a candidate set can be decided in Presburger arithmetic
because the table is periodic and each site has four neighbours. If
$x$ is absent, the exact closure is among the definable sets searched,
whereas if $x$ is present it has a finite activation history.
\end{proof}

\section{The propagation cone}\label{sec:cones}

To determine how far a finite seed can spread in each direction, we show
that, in the absence of a wall, an obstruction on some susceptible sites
suffices to stop a whole occupied halfplane.

Fix a stable doubly periodic table $b$ with period lattice $\Lambda$,
and put $U=U(b)$. We test halfplanes by their directions, as in the homogeneous
bootstrap rule of Bollob\'as, Smith and Uzzell~\cite[Definition~1.2]{BSU},
although our thresholds vary with the residue of the site. A finite seed
contained in $U$ never reaches $J(b)$, since every protecting fort lies
entirely in $J(b)$. For such seeds it suffices to count neighbours within $U$,
and we call a nonempty set $\Phi_U\subseteq U$ a \emph{relative fort} if
\begin{equation}\label{eq:relative-fort}
 |N(x)\cap(U\setminus\Phi_U)|\le 3-b(x)\qquad(x\in\Phi_U).
\end{equation}
Thus the sites in $U\setminus\Phi_U$ cannot start the first activation
in $\Phi_U$ by themselves. On the table of high rows from
Section~\ref{sec:intro}, an entire high row is a relative fort.

Let $\mathcal N(b)$ consist of the unit vectors $n$ for which a relative
fort lies in $\{x:n\cdot x\ge\theta\}$ for some real $\theta$. Use the
outward normal convention and put
\begin{equation}\label{eq:cone-definition}
   K(b)=\{v\in\mathbb R^2:n\cdot v\le0
                         \text{ for every }n\in\mathcal N(b)\}.
\end{equation}
For the constant tables of heights two and three respectively,
$\mathcal N(b)$ comprises the four coordinate directions and is empty,
although $U=\Z^2$ in both cases. To see this at height two, observe that
a coordinate halfplane is a fort, whereas for a unit normal with two
nonzero components a point of a proposed fort at distance strictly less
than $\min(|n_1|,|n_2|)$ above its projection infimum would lack both
descending neighbours. At height three, on the other hand, a fort contains
all the neighbours of each of its sites and so occupies the whole lattice.
The two calculations give $K(b)=\{0\}$ and $K(b)=\mathbb R^2$ respectively,
and only the second table satisfies the no-wall hypothesis below.

The same reasoning applies to the mesh of Figure~\ref{fig:mesh}, where
$U=M$. Since $M$ is connected and every site of $M$ has height three,
a relative fort meeting $M$ contains all of $M$. The mesh fits in no
halfplane, so its first cone is the whole plane.

We write $B_R(z)$ for the closed Euclidean disk and take the lattice
points of a region whenever we use it as a set of sites.

\begin{theorem}[The homogeneous propagation cone]\label{thm:cone}
Suppose $b$ has no wall. Then $K(b)$ is a closed rational polyhedral
cone and the following conclusions hold.
\begin{enumerate}
\item For every finitely supported $g:\Z^2\to\N$ there exists
$\omega_{\rm sup}<\infty$ such that
\[
            \operatorname{supp} C_b(g)\subseteq
            K(b)+B_{\omega_{\rm sup}}(0).
\]
\item If $S$ is finite and $A=\mathcal B_b(S)$ is infinite, the induced
graph on $A$ has unbounded treewidth and $K(b)$ has nonempty interior.
Outside a finite set and a fixed-width neighbourhood of $\partial K(b)$,
$A$ agrees with $U(b)\cap K(b)$. If $K(b)=\mathbb R^2$, then
$U(b)\subseteq A$ and $A\setminus U(b)$ is finite.
\end{enumerate}
\end{theorem}

\paragraph{The normals on a period cell.}
We can compute $\mathcal N(b)$ by recording which neighbours retain a
site in a relative fort.
For a residue $\alpha$ in $U$ let
$\deg_U(\alpha)$ count its physical neighbours in $U$, and set
$\mu_\alpha=\max\{0,\deg_U(\alpha)-(3-b(\alpha))\}$.
Choose a nonempty set $I_{\rm res}$ of such residues and, from each
$\alpha\in I_{\rm res}$, choose $\mu_\alpha$ distinct incidences
$\alpha\overset e\longrightarrow\beta$ ending in $I_{\rm res}$. Because the
label $e$ records the actual unit step, two incidences can have the same
quotient endpoint and still have different labels. For a fixed unit
direction $n$, assign to each selected residue $\alpha$ a lower cutoff
$\theta_\alpha$ for the projection $n\cdot x$. If a site of residue
$\alpha$ is at or above its cutoff, the chosen step $e$ keeps its endpoint
at or above the cutoff for $\beta$ provided
\begin{equation}\label{eq:cone-differences}
        \theta_\beta-\theta_\alpha\le n\cdot e
           \qquad(\alpha\overset e\longrightarrow\beta).
\end{equation}
Given a solution, take all retained sites $x$ with
$n\cdot x\ge\theta_{[x]}$. These form a relative fort, since each chosen
step stays in the set and every retained residue occurs somewhere above
its cutoff. Conversely, given a relative fort bounded below in projection,
retain the residues it represents and, for each $\alpha$, take the infimum
of $n\cdot x$ over its sites of that type. Along a sequence approaching
this infimum, one choice of $\mu_\alpha$ supporting incidences recurs, so
taking infima at their endpoints gives~\eqref{eq:cone-differences} even
for an irrational direction whose infimum is never attained.

For a fixed choice of incidences the difference inequalities are feasible
precisely when each directed simple cycle has total displacement
$t_{\rm cyc}$ with $n\cdot t_{\rm cyc}\ge0$. Summing the inequalities
around a cycle gives necessity. For the converse, add a vertex with
zero-cost edges to all retained types and give each chosen incidence cost
$n\cdot e$. Since no cycle has negative cost, shortest-path distances
from the new vertex are finite and satisfy the inequalities.

There are only finitely many choices of incidences on the period cell, so
intersecting the union of the resulting rational polyhedral cones with
the unit circle gives $\mathcal N(b)$. Choose rational generators of each
constituent cone, including both signs of a basis for its lineality space.
The nonzero generators then give finitely many directions whose inequalities
define $K(b)$, where a rational direction means one parallel to a nonzero
lattice vector. Since Proposition~\ref{prop:finite-forts} computes $U(b)$,
this construction gives $K(b)$ effectively even when a wall is present.
If there are no obstructing normals, the defining intersection is the whole
plane.

\begin{lemma}[A front in a rational direction]\label{lem:cone-front}
If $b$ has no wall and $n\in\mathcal N(b)$ is rational, there is a
binary closed set $A_n$ and a finite $\omega_{\rm fr}$ with
\[
 \{x:n\cdot x\le0\}\subseteq A_n\subseteq
 \{x:n\cdot x\le\omega_{\rm fr}\}.
\]
\end{lemma}
\begin{proof}
Start with the entire lower halfplane. We shall show that its closure
$A_n$ has a periodic limit on the far side and that this limit is empty.
Choose a nonzero period $t_{\rm tan}$ tangent to the boundary and a
period $t_{\rm out}$ with $n\cdot t_{\rm out}>0$. Translation by
$t_{\rm tan}$ preserves $A_n$, while $A_n\subseteq A_n+t_{\rm out}$
implies that membership along each orbit $x_{\rm rep}+\Z t_{\rm out}$
is nonincreasing in the outward direction. As only finitely many
representatives are needed modulo the two periods, there is a common
projection level above which $A_n$ agrees exactly with a doubly periodic
set $A_{\rm tail}$. Each stencil of this set occurs with the same heights
arbitrarily far in the region of agreement, and hence the set is closed.

Choose a relative fort $\Phi_U\subseteq\{x:n\cdot x\ge\theta\}$,
translate it by $m t_{\rm out}$, and attach an ordinary protecting fort
at each $J(b)$-neighbour of the translate. By periodicity there is a
common bound $R_{\rm fort}(b)$ for the radii of these forts about their
sites of attachment. Their union with the translated relative fort is an
ordinary fort, since each attached site keeps its supporting neighbours
in the fort that supplied it, while a site of the translated relative
fort sees outside the union only neighbours in its relative complement,
of which there are at most $3-b(x)$. By the radius bound, every site of the union has
projection at least $\theta+m(n\cdot t_{\rm out})-1-R_{\rm fort}(b)$.
Choose $m$ large enough that this lower bound is positive and a chosen
site of the translated relative fort lies in the region of agreement
with $A_{\rm tail}$. The ordinary fort then misses the initial halfplane
and remains vacant, so $A_{\rm tail}$ omits a site of $U$.

Consider the components of $A_{\rm tail}$ with respect to the common
period lattice of the set and table. A rank-one component would itself
be a wall by Lemma~\ref{lem:rank-one}, since every component of a binary
closed set is closed. A rank-two component, by Lemma~\ref{lem:rank-two},
would enclose the omitted site in an occupied simple circuit, making its
vacant component a finite ordinary fort, contrary to membership in $U$.
Thus only rank-zero components remain, and their diameters are uniformly
bounded. Yet from every site of $A_n$ we can trace predecessors in a
finite derivation to obtain an occupied path back to the initial
halfplane. If its starting point were sufficiently far out, this path
would have to leave its bounded tail component while still in the region
of agreement, which proves that no such site occurs.
\end{proof}

\begin{proof}[Proof of Theorem~\ref{thm:cone}(1)]
We use separated copies of a binary front to bound all count levels.
It suffices to consider $k=\max g>0$, since the zero case is immediate.
For each of the finitely many defining normals, take $k$ period translates
of the front indicator in Lemma~\ref{lem:cone-front}, placing their
transition bands so far apart that a nearest-neighbour stencil sees at
most one nonconstant summand. The sum $F$ then satisfies
$b+\Delta F\le3$, since at each site its Laplacian is zero or equals that
of a single front indicator. Translate the sum to put every pin on its
common plateau of value $k$. The sum vanishes beyond a fixed outward
level, so the comparisons for the several normals confine the support
to the intersection of the corresponding shifted halfplanes. By the
finite-generation theorem for polyhedra, this intersection is contained
in a bounded polytope plus its recession cone, which is $K(b)$. If
$K(b)=\mathbb R^2$, the assertion holds directly.
\end{proof}

\begin{lemma}[Motion of an occupied disk]\label{lem:motion}
Let $\Omega$ be a compact subset of $\mathbb S^1\cap\operatorname{int}K(b)$.
There are $\eta_{\max}>0$, $R_{\rm wit}<\infty$ and $R_0<\infty$ such
that for every $R\ge R_0$, $z\in\mathbb R^2$, $v\in\Omega$ and
$0<\eta\le\eta_{\max}$,
\[
 U\cap B_R(z+\eta v)\subseteq\mathcal B_b\bigl(U\cap B_R(z)\bigr).
\]
For each newly covered site $x$, the required derivation uses only
sites in $B_{R_{\rm wit}}(x)$. It also works in a medium agreeing with
$b$ on this disk whenever its seed sites are already occupied.
\end{lemma}
\begin{proof}
We seek finitely many derivations whose seeds lie far enough behind a
supporting line that they remain inside a large disk when its boundary
takes the place of the line. The assertion is vacuous when $U$ or
$\Omega$ is empty, so in the remaining case put
\[
 \mathcal N_{\rm test}(\Omega)=\{n\in\mathbb S^1:n\cdot v\ge0
                                           \text{ for some }v\in\Omega\}.
\]
This set is compact because it is the projection of a closed subset
of $\mathbb S^1\times\Omega$, and it misses $\mathcal N(b)$ because
every interior point of $K(b)$ has strictly negative scalar product
with each obstructing unit normal.

Fix a test normal $n$ and a target $x\in U$, and seed all $y\in U$ with
$n\cdot(y-x)<0$. If $x$ stayed vacant, the vacant part of $U$ would be
a nonempty relative fort in $n\cdot(y-x)\ge0$, making the test normal
an obstructing normal. Hence a finite derivation reaches $x$. For each
of its finitely many seed offsets $\upsilon$ from the target we have
$n\cdot\upsilon<0$, so the same derivation works with a common strict
margin on an open arc about $n$. Moreover, a period translates it to
any other target of the same residue and preserves every seed offset.
For each target residue the arcs cover the compact set of test normals,
so we may take a finite subcover. As there are only finitely many
target residues, we can now choose a common $\delta>0$ so that at each
test normal there is a derivation with $n\cdot\upsilon\le-\delta$ for
all its seeds. Choose $R_{\rm wit}$ to bound the distance to the target
of every site in these derivations, including their intermediate activations.

Take $0<\eta_{\max}<\delta/2$, then choose $R_0$ so that
$(R+\eta_{\max})^2-2R\delta+R_{\rm wit}^2\le R^2$ for all $R\ge R_0$.
At a newly covered site $x$ we have $R<|x-z|\le R+\eta_{\max}$, and
$n=(x-z)/|x-z|$ satisfies $n\cdot v>0$ by $|x-z-\eta v|\le R$.
The chosen seeds satisfy
\[
 |x+\upsilon-z|^2\le (R+\eta_{\max})^2-2R\delta+R_{\rm wit}^2\le R^2 .
\]
The seeds therefore belong to the old disk, and all later events of their
derivation take place within the stated witness radius.
\end{proof}

\begin{proof}[Proof of Theorem~\ref{thm:cone}(2)]
We first fill the angular interior and then use the arithmetic
description of a binary closure to bound the loss at its edges. If $A$
is infinite, Proposition~\ref{thm:wall} gives unbounded treewidth, and
therefore, by Lemma~\ref{lem:bags}, $A$ has simple occupied circuits
enclosing disks of arbitrarily large radius. Since every inactive
component enclosed by such a circuit is a finite fort, all the enclosed
susceptible sites are occupied. We thus obtain occupied $U$-disks of
arbitrarily large radii, though their centres may vary. Part~(1) also
forces $K(b)$ to have interior, for otherwise a bounded neighbourhood
of this rational cone would lie in a fixed-width rational strip, and
sweeping the strip by transverse sections of bounded size would give
bounded treewidth.

Enlarge a compact angular family $\Omega\subset\operatorname{int}K(b)$
slightly within the angular interior and apply Lemma~\ref{lem:motion}
to the enlarged family. Starting with one sufficiently large occupied
$U$-disk, iterate the disk motion along each chosen ray, shortening the
last step to reach any prescribed distance. All sufficiently distant
points in the original family of directions from the origin lie on rays
of the enlarged family from this fixed centre, so beyond one common
radius every susceptible site in the original directions is occupied.
If $K(b)=\mathbb R^2$, we may use the entire unit circle and move the
disk to any centre, including the origin. It follows that $U\subseteq A$,
while $A\cap J(b)$ is finite by finite protection.

For a proper $K(b)$, Corollary~\ref{cor:binary-definable} gives Presburger
definability of $A$. Restricting to the four closed orthants and changing
coordinate signs in each, we can apply the arithmetic characterization of
semilinear sets~\cite[Theorem~1.3]{GS} to write $(U\cap K(b))\setminus A$
as a finite union of linear sets $z_{\rm base}+\sum_{j=1}^{n_{\rm gen}}\N w_j$.
Every generator lies in $K(b)$, as we see by taking the limit of
$(z_{\rm base}+m w_j)/m$. An interior generator would give unbounded
missing sites in a compact set of interior directions. If $K(b)$ is
pointed, two nonzero generators on different boundary rays would give
the same contradiction along $w_i+w_j$, so every infinite piece lies
within $|z_{\rm base}|$ of a single boundary ray. For a halfplane all
generators lie on its boundary line, and the same distance bound applies
to the line even when both signs occur. Including the finite pieces in
the exceptional set gives the collar bound for missing sites. Of the
excess sites, only finitely many belong to $J(b)$, while part~(1) places
those outside $K(b)$ within bounded distance of its boundary.
\end{proof}

\begin{proposition}[Recognizing a periodic wall]\label{prop:recognize-wall}
Given a stable doubly periodic table $b$, we can decide whether it has
a wall and, if so, construct a finite periodic description of one.
\end{proposition}
\begin{proof}
A wall gives two closed halfplanes up to bounded boundary errors, so we
look for the ordinary forts on their far sides. In
\eqref{eq:cone-differences} retain all residue types, choosing
$\max\{0,b(\alpha)+1\}$ physical incidences at each, and let
$\mathcal D$ be the union of the resulting closed rational cones of
feasible vectors $n$ before restriction to unit directions. For $n\ne0$
in $\mathcal D$, the sites with $n\cdot x\ge\theta_{[x]}$ form an
ordinary fort. Since every residue has a threshold, this fort contains
the whole halfplane above $\max_\alpha\theta_\alpha$ and lies above
$\min_\alpha\theta_\alpha$. Conversely, an ordinary fort bounded below
in direction $n$ and containing every residue type gives such thresholds
by the infimum argument for~\eqref{eq:cone-differences}.

Suppose first that $\Gamma$ is a wall, so that we may apply the
double-ray argument of Lemma~\ref{lem:rank-one} to its finite quotient
by a tangential period. A walk from a wall site to its period translate
projects to a closed walk of nonzero displacement, so some simple cycle
in its decomposition has nonzero displacement and lifts to a periodic
double ray $\gamma$. Adjoin to $\Gamma$ all lattice sites on one side
of $\gamma$, and repeat the construction with the other side. Each
resulting set is closed, since an exterior site has no neighbour strictly
across the separating lattice path and its neighbours on the path already
belong to $\Gamma$. As in the proof of Proposition~\ref{thm:wall}, both
complements are ordinary forts, each confined to a halfplane and each
containing a farther whole halfplane. The two orientations of the strip
normal therefore give a nonzero vector of $\mathcal D\cap(-\mathcal D)$.

Conversely, this intersection is a finite union of rational
polyhedral cones, so if it contains a nonzero vector we may choose a
rational one $n$. Solve the two systems for $n$ and $-n$ with rational
potentials, then translate the two ordinary forts by opposite outward
periods. Their closed complements intersect in a band of finite width
that is periodic along any tangential period $t_{\rm tan}$. By moving
the forts far enough apart, we can arrange that the band contains a
central slab wide enough for a finite lattice path from $0$ to
$t_{\rm tan}$ and all its tangential translates. The union of these paths is
infinite and connected, and the component containing it is closed
because the band is closed. This component contains both $0$ and
$t_{\rm tan}$, so it is invariant under $t_{\rm tan}$ and hence is a wall. To construct it, compute
the finite quotient of the band by $t_{\rm tan}$ and take the component of
the projected origin. Its lift is exactly the component just constructed,
since each quotient path lifts from $0$ and invariance supplies all
translates of its endpoint. Every operation in the test is finite.
\end{proof}

\begin{example}[A six-site cell with a halfplane cone]\label{ex:proper-halfplane}
Take horizontal period two and vertical period three, with the heights
in increasing order of coordinates given by
\[
 \begin{array}{c|cc}
 y\bmod 3\;\backslash\; x\bmod 2&0&1\\ \hline
 0&3&3\\ 1&2&3\\ 2&3&0
 \end{array}
\]
Add one grain at $s=(1,0)$. We claim that the ordinary odometer is
the indicator of
\[
 A_+=\{(x,y):y\ge0\}\ \cup\ \{(2i,-1):i\in\Z\}.
\]
Indeed, a first toppling at $s$ starts the whole row $y=0$, in the
sense that every finite interval can be reached, and the row then starts
the even sites one row below and the odd sites one row above. Each even
site in row one, having height two, receives inputs from below and from
the side. Once it fires, its neighbour directly above, at height three
in row two, can fire on this single input and supply an even site of row
three, which starts the whole row. Continuing upwards activates the
positive-height sites in every band, after which each height-zero site
above the axis can receive all four inputs. Only finitely many rows and
sites are needed for any prescribed first toppling. Below the proposed
support, an odd site in row $-1$ receives only three inputs, an even
gate in row $-2$ receives only one, and no exterior high site has an
occupied neighbour. Hence $A_+$ is binary closed. Since exactly three
neighbours of $s$ belong to it, $\mathbf1_{A_+}$ satisfies the ordinary
upper inequality also at the added grain, and least action gives equality.

Every height-three site belongs to an infinite connected component of such
sites, and a fort meeting this component would have to contain it, since
each of its height-three sites requires all four neighbours. The remaining
sites are isolated from one another and each requires at least one neighbour
in a fort, so $J(b)$ is empty. An infinite connected closed set must likewise
meet a height-three site, since the other sites are isolated. From this
site the same row construction fills a whole height-three row and the
entire pattern above it, so the closed set fits in no strip.

The complement of $A_+$ is a fort bounded below in direction $-e_y$.
For every other unit vector $n$ we can choose a period $t$ with $t_y>0$
and $n\cdot t>0$, since these strict halfplanes intersect in an open set
of directions. Translating any proposed directional fort sufficiently
far along $t$ makes it miss $s$ while bringing one of its sites into
$A_+$, which the single seed activates. This excludes $n$, so
$\mathcal N(b)=\{-e_y\}$ and $K(b)$ is the upper halfplane.
\end{example}

\begin{example}[A wave in a pointed cone]\label{ex:pointed-wave}
Read the two rows $(3,1,2)$ and $(1,3,3)$ periodically, starting with column zero in row zero. Add three grains at $s=(0,1)$. The first wave fills a cone whose vertex lies two steps to the right of the source. Three sites topple a second time. More precisely, put
\[
 A=\{(x,y):2x+3|y-1|\le4\},\qquad T=\{(-2,1),(-1,1),(0,1)\}.
\]
Then $u_H=\mathbf1_A+\mathbf1_T$.
\end{example}

\begin{proof}
To check the upper bound, at a site outside $A$ put $d=2x+3|y-1|-4$.
A step to the left reduces $d$ by two, and at most one vertical step
reduces $d$ by three. Reducing $d$ modulo six shows that the background
heights on levels $d=1,2,3$ are $1,1,2$, respectively, so
$b+\Delta\mathbf1_A\le3$ off $A$. The same inequality holds on $A$.
After including the three grains and the second topplings, we need only
check $T$ and its neighbours. On row one, from $x=-3$ to $x=1$, the
resulting heights are $2,0,1,1,2$, and on each adjacent row they are
$2,3,2$ from $x=-2$ to $x=0$, so least action gives the asserted upper
bound.

For the reverse inequality we must reach every site in $A$. The first two
rounds of binary growth from $s$ give the nine sites $P$ consisting of
the five sites $-2\le x\le2$ in row one and the two sites $x=-1,0$ in
each adjacent row. Together these are precisely the sites of $A$ within
distance two of $s$. To continue the growth, write $(x,d)$ temporarily for the
pair $(x,1\pm d)$. Both members of each successive pair may enter in the
following order.
\[
 \begin{gathered}
 (-1,2),\ (-2,2),\ (-2,1),\ (-3,1),\ (-3,0),\\
 (-4,0),\ (-4,1),\ (-4,2),\ (-3,2),\ (-3,3).
 \end{gathered}
\]
This fills the columns of $A$ from $x=-3$ to $x=2$ and in particular
reaches both translates $s+(-3,\pm2)$. The original history can now
be run from either translated seed, so the closure contains both its
translates and in particular $P+(-3,\pm2)\subseteq\mathcal B_b(P)$.
At $x=j-3k$, $0\le j\le2$, the column of $A$ has radius
$2k+\mathbf1_{\{j=0\}}$ about row one for $k\ge0$. For $k\ge1$ the two
translates of this column by $(-3,\pm2)$ overlap and cover the next column
of the same residue. For each site of $A$, induction therefore gives a
finite legal history in which it topples once.

Subtracting $\mathbf1_A$ from the odometer leaves a nonnegative remaining
count. On $T$ the first wave leaves heights $H+\Delta\mathbf1_A$ equal to
$3,3,4$ from left to right, so stability forces a further toppling at $s$.
At a site of zero remaining count each neighbour of positive remaining
count contributes at least one to the final height. Applying this observation
first at $(-1,1)$ and then at $(-2,1)$ forces both sites to topple again.
This proves the formula.
\end{proof}

The binary closure of $s$ is $A$, since the first upper bound shows that
$A$ is closed. This closure contains arbitrarily large disks. If there
were a finite fort, we could translate it wholly inside one of these disks
and away from $s$, where it would have to remain vacant. Thus
$U(b)=\Z^2$, and Proposition~\ref{thm:wall} rules out a wall. Theorem~\ref{thm:cone}
now identifies $K(b)$ with the cone spanned by $(-3,2)$ and $(-3,-2)$,
of opening $2\arctan(2/3)$, since two distinct closed cones of positive
angle cannot agree away from bounded-width collars of their boundaries.
Here the two bulk counts of Theorem~\ref{thm:layers} are $0$ and $1$, and
the formula locates their interface exactly. Far along an edge, its distance
from the parallel ray based at $s$ is $4/\sqrt{13}$.

\section{Local penetration}\label{sec:penetration}

Return to the pile with three grains at every site of every fourth row and none in the
intervening rows. If we centre a large square on one of the height-three rows and prescribe a single occupied
site farther along the row, outside the square, then the sites along the row become occupied one
after another and growth reaches the centre without producing a circuit. The row itself is a
wall. In the absence of a wall, Theorem~\ref{thm:penetration} gives a different conclusion. Once
we fix a radius $r$ and put all the prescribed sites outside a sufficiently large square, growth
can reach its centre only if the occupied sites in the square contain a circuit enclosing a
square of radius $r$. The smaller square may have a different centre.

Write $\Box_m(z)=\{x\in\mathbb Z^2:\|x-z\|_\infty\le m\}$ and
$\partial\Box_m(z)=\Box_m(z)\setminus\Box_{m-1}(z)$. Distances and diameters below use the ambient maximum norm unless we specify a graph.

\begin{theorem}[Local penetration]\label{thm:penetration}
For a stable doubly periodic table $c$ with no wall and an integer
$r\ge1$, one can compute an integer $R=R(c,r)$ with the following
property. Let $A$ be a least binary closure whose rule agrees with
$c$ throughout $\Box_R(z)$ and whose prescribed sites all lie outside
that square. If $z\in A$, then $A\cap\Box_R(z)$ contains a simple
lattice circuit whose bounded complementary region contains
$\Box_r(w)$ for some $w\in\mathbb Z^2$. The rule and prescribed sites
outside $\Box_R(z)$ may be arbitrary.
\end{theorem}

Two features of the closure will enter the proof. First, a site $x$ in the square
belongs to $A$ whenever it has at least $4-c(x)$ occupied neighbours, so any finite growth
history that stays inside the square can be run there from its occupied seeds.
Second, every occupied site in the square acquired its required neighbours at
strictly earlier stages of the original growth, because the square contains
no prescribed site. This ordering will let us reconstruct growth between
separators even after discarding the events outside them.

Suppose the required circuit is absent and follow the components that still meet the outer
boundary as we work outwards from $z$. As long as each component along a chain has only one such
child, the sites between the two end separators can be reached from those separators alone. The
next lemma bounds the number of sites the two separators can reach together, even when their
union is disconnected, and this bounds the length of the chain because each intermediate
distance layer contributes a different site. The surviving branches must therefore at least
double in number at bounded intervals, although their distinct representatives lie in a square
whose area grows only quadratically with the number of steps.

\begin{lemma}[Bounding growth from two separators]\label{lem:packet-exclusion}
Let $c$ be stable, doubly periodic and without a wall. Given integers
$d\ge1$ and $\kappa\ge0$, one can compute integers $R_{\rm clr}$ and
$N_{\rm pair}$ as follows. Let $A$ agree with binary closedness for
$c$ throughout $\Box_R(z)$, in the sense that a site of this square
with at least its required number of neighbours in $A$ belongs to
$A$. Let $G_0$ be any component of the nearest-neighbour graph on
$A\cap\Box_R(z)$ with treewidth at most $\kappa$. For $R\ge R_{\rm clr}$
and all nonempty sets $P,P'\subseteq\operatorname{Vert}(G_0)\cap
\Box_{R-R_{\rm clr}}(z)$ of diameter at most $d$ each, one has
\begin{equation}\label{eq:penetration-two-sets}
                 |\mathcal B_c(P\cup P')|\le N_{\rm pair}.
\end{equation}
Here the closure on the left uses $c$ on the full lattice.
\end{lemma}
\begin{proof}
Fix a period lattice $\Lambda$ for $c$. To list the nonempty sets of diameter at most $d$ up
to translation by $\Lambda$, choose an anchor in each set and record its residue together
with the offsets of the remaining sites. These offsets form a subset of $\Box_d(0)$, so the list
is finite and effective even if it contains redundant representatives.

For each representative we run the synchronous stages of its binary closure on $c$. Stability
confines the candidates for the next stage to the one-step neighbourhood of the current finite
stage, so at each stage we can test whether it is fixed and whether its induced physical graph
has treewidth greater than $\kappa$. For the second test it suffices to enumerate vertex
elimination orderings. We stop as soon as either test succeeds. Indeed, a finite closure reaches
a fixed stage, while an infinite closure on this wall-free table has unbounded treewidth by
Proposition~\ref{thm:wall} and therefore contains a finite subgraph of treewidth greater than
$\kappa$. All vertices of this subgraph enter after finitely many rounds, so the second test
eventually detects it. Thus the stopping test needs only the period cell and the given
treewidth bound when run on a table without a wall.

When the fixed-stage test succeeds we record the entire closure, and when the treewidth test
succeeds we record the stages up to and including the first such stage. Either choice is valid
if both tests succeed. To see why a treewidth witness excludes its representative sufficiently
deep in $G_0$, suppose a period translate of the seed lies in $\operatorname{Vert}(G_0)$ and its
recorded history fits in $\Box_R(z)$. By local closedness, induction on the stages puts every
site of the translated history in $A$. Since each nonseed site has a physical path of earlier
sites leading back to a seed, and the entire path lies in the box, every site of the history
belongs to $G_0$. Thus $G_0$ would already contain a finite graph of treewidth greater than
$\kappa$, regardless of whether the seeds are connected or how the subsequent growth proceeds.

For the recorded complete one-set closures, let $R_{\rm fin}$ bound the distance of their sites
to their respective seed sets and let $N_1$ bound their sizes, using zero bounds when the list
is empty. If $P$ and $P'$ are at distance greater than $2R_{\rm fin}+2$ and both types produced
a complete closure, then the closures are at distance greater than two. No outside site can
therefore have a neighbour in both closures, and since each closure alone satisfies the
closedness test, their union is closed. It follows that the closure from the union of the seeds
has size at most $2N_1$.

If the distance is at most $2R_{\rm fin}+2$, the displacement between a chosen anchor of $P$ and
one of $P'$ has norm at most $2d+2R_{\rm fin}+2$. We can therefore list all such pairs of types
and relative placements modulo the common period lattice, respecting both anchor residues, and
apply the same stopping test to the union of each placed pair, including $P=P'$. Let $N_2$ bound
the sizes of the recorded complete pair closures, taking zero if there are none. If a pair
produced a finite history of treewidth greater than $\kappa$, its two seed sets cannot both lie
in $G_0$ far enough inside the square to replay that history. Indeed, even when the union of the
seed sets is disconnected, each derived site is joined to $G_0$ through a seed, so replay would
put a subgraph of treewidth greater than $\kappa$ in $G_0$.

For a one-set treewidth witness use its chosen seed anchor, and for an ordered pair
use the anchor of its first set. Choose $R_{\rm clr}$ larger than the distance from
that anchor to every site in the entire recorded history, taking the maximum over
all witnesses in both lists and setting $R_{\rm clr}=1$ if neither list has a witness. Whenever all seed sites lie in
$\Box_{R-R_{\rm clr}}(z)$, every such translated witness fits in $\Box_R(z)$. A one-set type
encountered this deep in $G_0$ must therefore have a recorded complete closure, as must a nearby
pair type encountered there. For a distant pair the two one-set bounds apply, so $N_{\rm
pair}=\max(2N_1,N_2)$ gives \eqref{eq:penetration-two-sets}.
\end{proof}

\begin{proof}[Proof of Theorem~\ref{thm:penetration}]
For a fixed $r$ we use $d=d(r)=4r+11$ and
$\kappa=(2d+1)^2-1$ throughout the proof. Take $R_{\rm clr},N_{\rm pair}$ from
Lemma~\ref{lem:packet-exclusion} for these parameters and compute the
first positive $n$ such that
\[
       2^{\lfloor n/(N_{\rm pair}+2)\rfloor}>
                       (2d(n+1)+1)^2.
\]
Since the left side grows exponentially in $n$, the search terminates and we may set $R=d(n+1)+R_{\rm clr}+3$.

\noindent\textit{Step 1. Replaying growth from the boundary.}\enspace
Suppose the asserted circuit is absent. Let $G_0$ be the component of
$z$ in the physical graph induced on $A\cap\Box_R(z)$, and put
\[
        S_\partial=\operatorname{Vert}(G_0)\cap\partial\Box_R(z).
\]
An occupied neighbour of a vertex in $G_0\setminus S_\partial$ lies
in the square and hence in the same physical component. The only
occupied contacts across the cut around $G_0\setminus S_\partial$
therefore lie in $S_\partial$, and there are no prescribed sites
inside. By Lemma~\ref{lem:local-replay}, prescribing $S_\partial$ on
the full table $c$ recovers every vertex of $G_0$. Since $z\in G_0$
and every threshold on $c$ is positive, the seed set $S_\partial$
must be nonempty.

\noindent\textit{Step 2. The marked components.}\enspace
Lemma~\ref{lem:bags} gives a tree decomposition of $G_0$ with bag
diameter at most $d$ and treewidth at most $\kappa$, since an enclosing
geometric square of radius $r$ with lattice centre contains the
corresponding lattice square $\Box_r(w)$. By
Lemma~\ref{lem:chordal-shadows} there is a chordal completion $G$ on
the same vertex set with edge lengths at most $d$. Rooting the completion at $z$ and writing $B_i^G(z)$ for its intrinsic ball, we have
$B_i^G(z)\subseteq\Box_{di}(z)$, and every component $Y$ of
$G-B_i^G(z)$ has a nonempty clique of neighbours $P(Y)$ in layer $i$. By the same edge bound the clique has ambient diameter at most $d$, including for $i=0$.

At each level mark a component of $G-B_i^G(z)$ when it contains a site of $S_\partial$. Each
component at level $i+1$ lies in a unique component at level $i$, and for all the levels we
shall use, namely $i\le n+1$, the ball $B_i^G(z)$ misses $S_\partial$ because $di\le
d(n+1)<R-R_{\rm clr}$. Thus every marked component up through level $n$ has at least one marked
child. At level zero at least one component is marked, since $z$ lies in the strict interior and
$S_\partial$ is nonempty.

\noindent\textit{Step 3. Bounding an unbranched chain.}\enspace
Consider nested marked components $Y_i\supseteq\cdots\supseteq Y_j$ at
levels $i<j\le n$, and suppose that $Y_{i'+1}$ is the only marked child
of $Y_{i'}$ for each $i\le i'<j$. Identifying components with their
vertex sets, put
\[
       P_i=P(Y_i),\qquad P_j=P(Y_j),\qquad
       X=Y_i\setminus(Y_j\cup P_j),
\]
so that $X$ lies between the two end cliques. A boundary seed in $Y_i$ stays outside the balls
through level $j$, and at each step the child containing it is marked. The uniqueness of the
marked child therefore forces the seed to belong to $Y_j$, leaving $X$ without boundary seeds.
An edge of $G$ from $X$ to the complement of $Y_i$ ends in $P_i$, while an edge from $X$ into
$Y_j$ would have to start in $P_j$, which is disjoint from $X$. Thus every edge leaving $X$ ends
in $P_i\cup P_j$, and in particular this holds for the physical edges of $G_0$.

Since $X$ misses the square boundary, each occupied physical neighbour
of a vertex in $X$ belongs to $G_0$. The preceding separation therefore
puts every occupied contact across the cut around $X$ in $P_i\cup P_j$.
There are no original seeds in $X$, and the rule there is $c$, so we may
replay from these two cliques by Lemma~\ref{lem:local-replay}. Both lie in
$\Box_{R-R_{\rm clr}}(z)$, so Lemma~\ref{lem:packet-exclusion} gives
\[
               X\subseteq\mathcal B_c(P_i\cup P_j),
               \qquad |X|\le N_{\rm pair}.
\]
To bound the length of the chain, take a shortest path in $G$ from
$z$ to a closest vertex of $Y_j$. After layer $i$ the path stays
outside $B_i^G(z)$ and ends in $Y_j\subseteq Y_i$, so this part of
the path lies in $Y_i$. Since both $P_j$ and $Y_j$ lie in layer $j$ or beyond, the vertices of the path in layers
$i+1,\ldots,j-1$ belong to $X$. Each of these $j-i-1$ layers therefore contributes a distinct
vertex to the count above, giving $j-i-1\le N_{\rm pair}$.

\noindent\textit{Step 4. Counting the branches.}\enspace
Fix a marked component at level $i$ for which $j=i+N_{\rm pair}+2$ satisfies $j\le n$. If it had only one marked descendant at level $j$,
the chain leading to that descendant would have a unique marked
child at each step, since any other marked child would also have a
descendant at level $j$. Such a chain would have $j-i-1=N_{\rm pair}+1$, contrary to Step~3, so every marked component
has at least two marked descendants after $N_{\rm pair}+2$ steps.

Distinct marked components have disjoint descendants, so the number of marked components at
least doubles in each complete block of $N_{\rm pair}+2$ levels. Since every marked component
still has a marked descendant through the remaining levels, there are at least $2^{\lfloor
n/(N_{\rm pair}+2)\rfloor}$ marked components at level $n$. A shortest path from $z$ to a
nearest vertex of each component gives a vertex of layer $n+1$ in that component, and the
vertices obtained in this way are distinct. They must all lie in $\Box_{d(n+1)}(z)$, whose
$(2d(n+1)+1)^2$ sites are too few by the choice of $n$.
\end{proof}

For Example~\ref{ex:proper-halfplane} we can bound the radius directly. If $z$ is occupied, the
nearest row $y=a\equiv0\pmod3$ contains $z$ or a height-three neighbour of $z$, so we can fill
the interval in that row from the greatest even integer at most $z_x-r-1$ to the least even
integer at least $z_x+r+1$. In the next row the odd sites enter from below, after which the even
sites can enter from below and the side. The even sites two rows above now start the next full
interval three rows above, giving each remaining odd site in the intermediate row of residue two
all four inputs. Repeating the construction on the same interval fills a rectangle of height
$h=3\lceil(2r+2)/3\rceil$ that lies in $\Box_{h+1}(z)$ and whose perimeter strictly encloses
$\Box_r((z_x,a+r+1))$. For $r=1$ the fourth row above $a$ fills from the third by the same
odd-then-even rule, so radius five suffices.

To see that five is sharp, take a distant odd pin on row zero that reaches $z=(0,-1)$. Its
closure lies in the closed set $A_+$ of Example~\ref{ex:proper-halfplane}, and since the sites
of $A_+$ below row zero have degree one, every circuit in $\Box_4(z)$ must lie in $0\le y\le3$.
This leaves too few interior rows to enclose a square of radius one.

A finite closure can pass the treewidth test in Lemma~\ref{lem:packet-exclusion} even on a
wall-free table. To see this, place identical, widely separated squares of height three in a
periodic array, border each by one layer of sites of height zero and give every remaining site
height three. The remaining sites form a connected exterior component with two independent
periods, and every infinite connected set must meet it because the complement has only finite
components. Any closed set meeting the exterior contains the whole component by propagation
through sites of height three, so the table has no wall. A single seed at the centre of a framed
square fills exactly that square, since each site in the frame has fewer than four neighbours in
the square. By choosing the square sufficiently large we can nevertheless make an intermediate
stage contain a square grid of treewidth greater than any fixed $\kappa$, as the disjoint row
and column segments in the proof of Lemma~\ref{lem:rank-two} show. Thus the treewidth test
certifies the finite local obstruction as soon as it appears, even though growth stops at the
frame.

\section{Successive waves}\label{sec:layers}

Let $b$ be stable and doubly periodic and let $g:\Z^2\to\N$ have finite support. To follow one wave at a time, cap the prescribed counts at
$j$ by putting $g_j=\min(g,j)$ and $V_j=C_b(g_j)$ for $0\le j\le\max g$. The field $V_j+1$ is admissible for $(b,g_{j+1})$, so monotonicity gives
\[
                    0\le D_{j+1}:=V_{j+1}-V_j\le 1
                    \qquad(0\le j<\max g).
\]
The next wave consists of the sites where $D_{j+1}=1$, which may include sites where $V_j$ was zero. On the mesh in Figure~\ref{fig:mesh} the second wave is a strip three rows wide. In general the preceding waves leave one of the periodic tables $c_i=b+\Delta p_i$ of \eqref{eq:phases} deep inside the current cone, and the question is how close the next wave comes to its edges.

All cones below have vertex at the origin, and each boundary collar has fixed Euclidean width. A halfplane has two opposite
boundary rays, while the whole plane has empty boundary.

\begin{theorem}[Successive periodic phases]\label{thm:layers}
Put $k=\max g$ and $V=C_b(g)$. For some integer $0\le m_{\rm cone}\le k$
there are full-dimensional closed rational convex cones
\[
 \mathbb R^2=W_0\supseteq W_1\supseteq\cdots\supseteq W_{m_{\rm cone}},
\]
and phase indices $s_0=0$, $s_{h+1}-s_h\in\{0,1\}$ with the following
properties. At every refinement $c_{s_h}$ has no wall and
$W_{h+1}=W_h\cap K(c_{s_h})$. On $W_h\setminus W_{h+1}$ the field
$V$ equals $p_{s_h}$, and on the final cone it equals $p_{s_{m_{\rm cone}}}$,
outside a finite set, a common-width collar of the boundary rays,
and at most one further finite-width strip of rational direction.
The same exceptional regions work throughout. Repeated cones are allowed.

Extend the collars along their supporting lines and include the further
strip if present. After parallel strips are combined and a finite centre
removed, the restriction of $V$ to each resulting end is ultimately
periodic in its longitudinal coordinate. The graph of $V$ is Presburger
definable, and its value at a given site is uniformly computable.
\end{theorem}

\subsection{Reaching the edge of a cone}
To reach a boundary ray we shall cut a homogeneous derivation along a
line. Lemma~\ref{lem:local-replay} identifies the sites we need to
supply on the other side.

\begin{lemma}[Replay after cutting a homogeneous derivation]\label{lem:halfplane-replay}
Let $A=\mathcal B_c(S)$ and let $\Pi$ be a closed halfplane. Let
$A_{\rm loc}$ be a binary closure in another medium whose rule agrees
with $c$ on $A\cap\Pi$. Suppose $S\cap\Pi\subseteq A_{\rm loc}$.
If every site of $A\setminus\Pi$ adjacent to $A\cap\Pi$ is in
$A_{\rm loc}$, then $A\cap\Pi\subseteq A_{\rm loc}$.
\end{lemma}
\begin{proof}
Apply Lemma~\ref{lem:local-replay} with $D=\Pi\cap\Z^2$ and
$H=A_{\rm loc}$. For each target the retained derivation uses only
finitely many seeds and contacts, so we can first concatenate finite
histories supplying them.
\end{proof}

For two closed polyhedral cones the distance to their intersection is
controlled on the first cone by the distance to the second. More
precisely, there is a constant $\chi(\mathscr C_1,\mathscr C_2)$ such that
\begin{equation}\label{eq:layers-intersection}
 x\in\mathscr C_1,\quad \operatorname{dist}(x,\mathscr C_2)\le\varepsilon
 \quad\Longrightarrow\quad
 \operatorname{dist}(x,\mathscr C_1\cap\mathscr C_2)
 \le\chi(\mathscr C_1,\mathscr C_2)\varepsilon .
\end{equation}
In the maximum norm, projecting the linear inequalities for the epigraph of each distance function gives homogeneous piecewise linear functions, so $\mathscr C_1$ admits a subdivision into finitely many pointed cones on each of which both distances are linear. On a generating ray where the distance
to $\mathscr C_2$ vanishes, the distance to the intersection vanishes too. A bound on the ratio of the two distances on the remaining generators therefore extends by nonnegative linear combinations to the whole cone, and equivalence of norms gives \eqref{eq:layers-intersection} for Euclidean distance as well, even for lower-dimensional intersections.

\begin{lemma}[Transfer to a boundary ray]\label{lem:transfer}
Let $c$ be stable and periodic with no wall, $U=U(c)\ne\varnothing$,
and let $W$ be a full-dimensional closed rational convex cone. A binary
closure $A_{\rm loc}$ starts from finite pins in a medium agreeing with
$c$ in $W$ off a boundary collar and a finite set. Let $E$ be the union
of the complement of $W$, that collar, the finite set, and the pins.
Suppose that for every finite $R,R_{\rm deep}\ge0$ there exists a centre
$z\in W$ with
\[
 \operatorname{dist}(z,E)> R+R_{\rm deep},\qquad
 U\cap B_R(z)\subseteq A_{\rm loc}.
\]
If $W'=W\cap K(c)$ has interior, then $A_{\rm loc}$ agrees with $U$ on
$W'$ outside a boundary collar of $W'$ and a finite set.
\end{lemma}
\begin{proof}
Call a disk supplied if all its $U$-sites are in $A_{\rm loc}$.
We first move a supplied disk along directions in the interior of $K(c)$ and use the occupied sites obtained in this way to choose, for each edge of $W'$ on $\partial K(c)$, a single period translate on which the seeds and every contact across the cut are already occupied. Once this translate is fixed, Lemma~\ref{lem:halfplane-replay} allows us to replay a finite derivation for each target on the retained side. A sufficiently deep site of $J(c)$ cannot
be occupied because it has a protecting finite fort of uniformly bounded radius,
wholly in the homogeneous medium and disjoint from the pins, so it remains to show occupation on $U$.

\begin{figure}[tb]
\centering
\DukeFigure{In the left diagram, two cones share a vertex. Their intersection contains a shaded sector between a horizontal ray and an upward-sloping boundary ray. In the right diagram the sector's vertex has moved right along the horizontal ray to the start of the supplied cut. Its lower edge follows the cut. Its upper edge runs parallel to the original sloping ray, drawn dashed.}{%
\includegraphics[width=.94\linewidth]{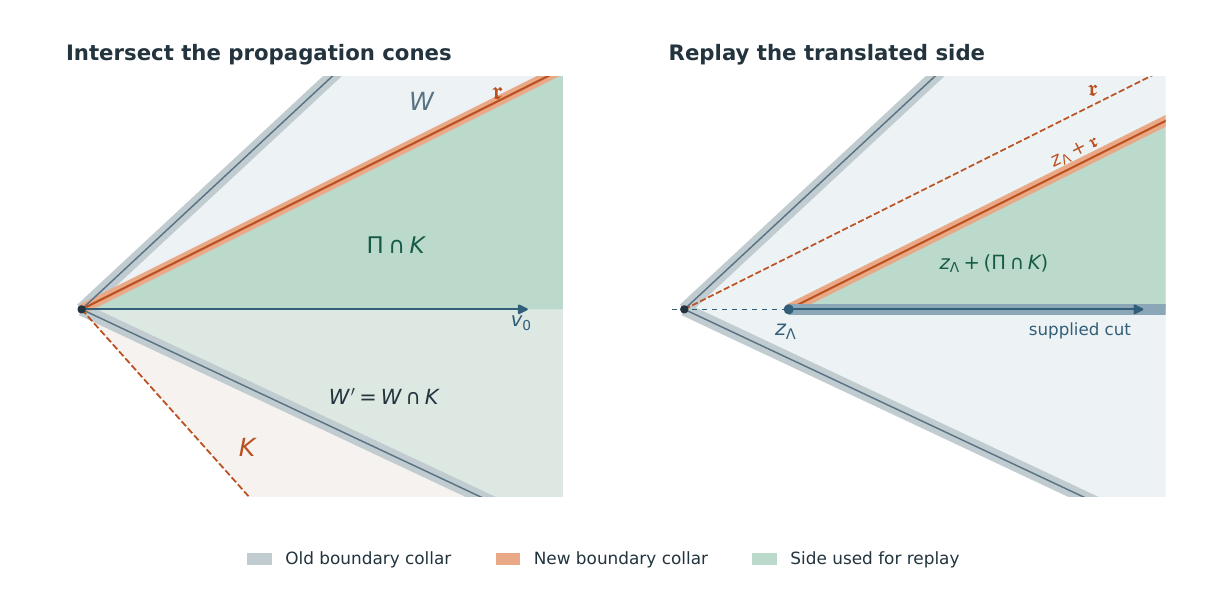}}
\caption{On the left, $\Pi\cap K$ is the sector between $v_0$ and the boundary ray $\mathfrak r$. On the right, the translated sector starts at $z_\Lambda$. Its lower edge follows the supplied cut.}
\label{fig:layers-transfer}
\end{figure}

\noindent\textit{Step 1. Interior motion and clearance.}\enspace
Write $K=K(c)$ and consider a compact family $\Omega$ of directions strictly inside $K$. By Lemma~\ref{lem:motion} a sufficiently large supplied disk of radius $R$ can move along a segment with direction in $\Omega$ whenever the $(R+R_{\rm wit})$-neighbourhood of the segment misses $E$. Here $R_{\rm wit}$ bounds every site in the finite witnesses, including the intermediate sites, so we may carry out the motion in finitely many permitted steps, shortening the last step. If $W'=\mathbb R^2$, we can take
all directions at once because $W=K=\mathbb R^2$ and $E$ is
finite. Outside a disk containing $E$ with the required clearance, any two sufficiently distant centres can be joined by a polygonal path with that clearance, and hence one supplied disk suffices to reach every sufficiently distant $U$-site. When $E$ is empty, the path may be a straight segment.

Suppose now that $W'$ is proper. Choose a rational direction $v_0$ of unit
length in its interior and a small closed angular interval $I_{\rm ang}$ about
$v_0$ in the same interior. Take $\Omega$ to be this interval together with
the angular sectors from $v_0$ to each edge of $W'$ lying in
$\operatorname{int}K$. This family is compact in $\operatorname{int}K$.
For these directions take $R_0,R_{\rm wit}$ from Lemma~\ref{lem:motion}.
Since $U$ is nonempty and periodic, $r_U=\sup_z\operatorname{dist}(z,U)$
is finite. We can now fix the seed and its homogeneous closure by taking
\[
 R_\circ\ge\max\{R_0,r_U\},\qquad
 A_\circ=\mathcal B_c\bigl(U\cap B_{R_\circ}(0)\bigr).
\]
Disk motion along $v_0$ makes $A_\circ$ infinite, and
$A_\circ\subseteq U$ since each site in $J(c)$ is protected by a fort
disjoint from the seeds. By Theorem~\ref{thm:cone} we may choose an
outer width $\omega_\circ$, an inner width $h$ and a finite set $F_\circ$
such that
\[
 \begin{aligned}
 A_\circ&\subseteq K+B_{\omega_\circ}(0),\\
 \{x\in U\cap K:\operatorname{dist}(x,\partial K)>h\}
     &\subseteq A_\circ\cup F_\circ .
 \end{aligned}
\]
For $K=\mathbb R^2$ we may take $h=0$ and $F_\circ=\varnothing$.

For each edge $\mathfrak r$ of $W'$ on $\partial K$, let $\Pi$ be the closed
halfplane bounded by $\mathbb R v_0$ on the side of $\mathfrak r$,
as in Figure~\ref{fig:layers-transfer}. Then $\Pi\cap K$ is the sector
from $v_0$ to $\mathfrak r$ and lies in $W'$, since the directions of the
proper cone $K$ form an arc of length at most $\pi$ with $v_0$ in its
interior. This also covers the case where $K=W'$ is a halfplane. In
these cases $-v_0\notin K$, and we put
$\delta_-=\operatorname{dist}(-v_0,K)>0$ and
$L_-=(1+\omega_\circ)/\delta_-$. Choose one clearance satisfying
\[
 \begin{aligned}
 R_{\rm safe}&>R_\circ+R_{\rm wit}+2,\\
 R_{\rm safe}&>\max\{\chi(\Pi,K)\omega_\circ,L_-\}+2
       &&\text{for each edge on }\partial K.
 \end{aligned}
\]
When there are no such edges the first inequality suffices.

\noindent\textit{Step 2. Placing the disk.}\enspace
The first supplied disk may have its centre outside $W'$, so we begin by choosing two distinct directions in $I_{\rm ang}$ and a unit linear functional $\varphi$ nonnegative on $W'$ and positive on $I_{\rm ang}$. Enclose the finite exceptional sites and pins, if any, in a disk enlarged by $R_{\rm safe}$. The disk hypothesis lets us start deep in $W$ and far enough away that this enlarged disk subtends a smaller angle than the angle between our two directions. At least one of the two forward rays therefore misses it, and if there are no exceptional sites or pins we may start deep in $W$ and use either ray.

When $W$ is proper, the chosen ray starts deep in $W$ and points into
its interior, so it stays clear of the boundary collar and its distance
from $W^c$ grows without bound. We may therefore move the supplied disk
far enough along the ray to reach a centre $z_*$ such that
\[
                        z_*+W'+B_{R_{\rm safe}}(0)\ \subseteq\ \mathbb R^2\setminus E.
\]
Indeed, the clearance from the boundary at $z_*$ holds throughout $z_*+W'$, since $W'\subseteq W$ and $W+W\subseteq W$. To clear the finite exceptional sites as well, observe that $\varphi$ increases without bound along the ray. When the enlarged exceptional disk is present, we can thus make $\varphi(z_*)$ exceed its maximum there, and since $\varphi$ is nonnegative on $W'$, the strict inequality persists throughout $z_*+W'$. For $W=\mathbb R^2$ this same choice suffices, since there is no boundary collar to clear.

Moving disks from $z_*$ in all directions in $I_{\rm ang}$ supplies
a sector about $z_*+\mathbb R_+v_0$, so that for each fixed width all the $U$-sites within that distance of the ray lie in the supplied sector sufficiently far ahead. Our choice of $\Omega$ also allows these motions in
the sector from $v_0$ to any edge of $W'$ in $\operatorname{int}K$,
so its entire translate from $z_*$ is supplied.

\noindent\textit{Step 3. Supplying the cut.}\enspace
Fix an edge on $\partial K$ and its halfplane $\Pi$. We seek one period
translate $z_\Lambda$ for which every seed and every occupied contact
across the translated cut is already supplied. To locate the contacts,
first work at the origin. A site of $A_\circ\setminus\Pi$ adjacent to
$A_\circ\cap\Pi$ is within one step of the cut line. If its orthogonal
projection on the line is $-t v_0$ with $t>0$, then its distance from
$K$ is at most $\omega_\circ$, whence
$t\delta_-=\operatorname{dist}(-t v_0,K)\le1+\omega_\circ$.
Thus the longitudinal coordinate of every contact is at least $-L_-$,
and its absolute transverse coordinate is at most one.

Let $\rho$ be a covering radius of the period lattice, and choose a
half-angle $0<\beta<\pi/2$ for which the closed sector about $v_0$
lies in $I_{\rm ang}$. With $z_*$ fixed as in Step~2, first take $T$
and then a period vector $z_\Lambda$ satisfying
\[
 \begin{aligned}
 T&>\rho+\max\{L_-,R_\circ\}
                 +\frac{\rho+\max\{1,R_\circ\}}{\tan\beta},\\
 \bigl|z_\Lambda-(z_*+Tv_0)\bigr|&\le\rho .
 \end{aligned}
\]
Relative to $z_*$, every translated contact and every translated seed
has longitudinal coordinate at least $T-\rho-\max\{L_-,R_\circ\}$
and absolute transverse coordinate at most $\rho+\max\{1,R_\circ\}$.
They all belong to $U$ by periodicity, so the sector supplied in
Step~2 contains them all.

The same bounds put $z_\Lambda-z_*$ in that sector and hence in $W'$.
On the retained side, \eqref{eq:layers-intersection} gives
\[
 (z_\Lambda+A_\circ)\cap(z_\Lambda+\Pi)
 \ \subseteq\ z_\Lambda+(\Pi\cap K)+B_{\chi(\Pi,K)\omega_\circ}(0).
\]
Since $\Pi\cap K\subseteq W'$, the clearance at $z_*$ puts the retained
sites and their nearest neighbours in the homogeneous region. With
this one translate fixed, Lemma~\ref{lem:halfplane-replay} now supplies
every site of $(z_\Lambda+A_\circ)\cap(z_\Lambda+\Pi)$.

\noindent\textit{Step 4. The boundary collar.}\enspace
Take $D$ larger than $|z_*|$ and the lengths of all translates
$z_\Lambda$ used in Step~3, and use the inner width $h$ fixed in
Step~1. If a $U$-site $x\in W'$ has
$\operatorname{dist}(x,\partial W')>D+h$, subtracting any of these
translations leaves it in $W'$ at distance greater than $h$ from $K^c$. When $x$ is also more than $D$ from the line $\mathbb R v_0$, the
subtraction keeps it on the same side of the cut, so the motion or
replay on that side supplies $x$ apart from the translated finite
exceptions.

It remains to consider the strip within distance $D$ of the line. Its points in $W'$ with negative longitudinal coordinate form a bounded set because $-v_0\notin W'$, while sufficiently far in the positive direction the strip lies in the supplied sector from $z_*$. Thus only a finite set and a fixed collar of $\partial W'$ remain.
\end{proof}

\subsection{What one more wave changes}
To determine the growth rule for $D_{j+1}$, we identify its occupied set with the least binary closure of $\{g\ge j+1\}$ for the table $b+\Delta V_j$. The
constant $j$ bounds $V_j$, so $V_j=j$ on $\{g\ge j+1\}$ and $V_j\ge g_{j+1}$ elsewhere, giving $(g_{j+1}-V_j)_+=\mathbf1_{\{g\ge j+1\}}$. Subtracting $V_j$ from $V_{j+1}$ gives a field admissible for the residual table with this pin, while adding $V_j$ to any field admissible for the residual problem gives one admissible for $(b,g_{j+1})$. These two comparisons show that the least fields differ by $V_j$. All residual heights are at most three, and an unpinned site of negative height
cannot enter because it would need more than four neighbours.

Every field admissible for $(b,g)$ bounds each capped field $V_\ell$, since $g_\ell\le g$. In particular, for every
$i\ge0$ and $0\le\ell\le k$ we have
\begin{equation}\label{eq:layers-comparison}
                 V_\ell\le p_i+C_{c_i}\big((g-p_i)_+\big).
\end{equation}
Indeed, the right side dominates $g$ and $c_i=b+\Delta p_i$ gives the height
inequality. When $c_i$ has a wall, Proposition~\ref{thm:wall} confines the correcting term to one rational strip, whereas in the absence of a wall Theorem~\ref{thm:cone} confines it to a fixed neighbourhood of $K(c_i)$. Both results allow the full pin height in $(g-p_i)_+$.

Suppose the current field $V_j$ agrees with $p_s$ on a cone $W$ away
from its collar and a finite set. Wherever this equality holds and the
correction in \eqref{eq:layers-comparison} with $i=s$ vanishes, we have
$p_s=V_j\le V_\ell\le p_s$ for every later cap $\ell$, which explains why a discarded region keeps its table. A wall for $c_s$, or an intersection
$W\cap K(c_s)$ of dimension at most one in the wall-free case, confines
the correction in $W$ to a single strip. When the intersection has interior, the next table there depends on whether the wave reaches sites in $W$ arbitrarily far from the exceptional region of the current rule.

\begin{proposition}[The induction through one wave]\label{prop:wave-invariant}
At stage $j$ before termination let $W_0\supseteq\cdots\supseteq W_j=W$
and $s_0,\ldots,s_j=s$ be the recorded cones and indices of
Theorem~\ref{thm:layers}. There are a finite set $F$ and a width
$\omega\ge0$ such that, if
$\mathcal E_i=F\cup\{x:\operatorname{dist}(x,\partial W_i)\le\omega\}$,
then
\[
\begin{aligned}
 V_j(x)&=p_s(x)     &&\text{for }x\in W_j\setminus\mathcal E_j,\\
 V_\ell(x)&=p_{s_h}(x) &&\text{for }x\in(W_h\setminus W_{h+1})\setminus
                      \textstyle\bigcup_{i=0}^j\mathcal E_i
\end{aligned}
\]
for every $0\le h<j$ and $j\le\ell\le k$ in the second line. Thus a
discarded region retains its table through the final cap $V_k$, while
the first line specifies only the current cap on the remaining cone.

For $j<k$ a wall for $c_s$, or a wall-free $c_s$ with
$\dim(W\cap K(c_s))\le1$, fixes the final field on the remaining cone
away from the recorded exceptions and at most one further strip.
Otherwise $W_{j+1}=W\cap K(c_s)$ has interior. If the occupied sites of
$D_{j+1}$ in $W$ stay within bounded distance of the exceptional region
$E$ defined in the proof, we keep $s_{j+1}=s$. If their distances from
$E$ are unbounded, we set $s_{j+1}=s+1$. Both choices preserve the two
equalities at stage $j+1$.
\end{proposition}
\begin{proof}
A later wave may re-enter the collar of a discarded region, so we choose
its width from \eqref{eq:layers-comparison} with the full pins $g$, which
bounds every later cap at once. The assertion holds initially with $W_0=\mathbb R^2$, $s_0=0$ and $V_0=0$. For the induction step, write $E_{\rm fin}$ for the finite exceptional set of the current equality and $\omega$ for its collar width. A point
deep in $W$ is deep in every containing cone, since their complements
are contained in $W^c$. To account for the four neighbours as well as the centre in the
height formula, take the exceptional region to be exactly
\[
 E=W^c\ \cup\ \{x:\operatorname{dist}(x,\partial W)\le\omega+1\}
     \ \cup\ \bigl(E_{\rm fin}+B_1(0)\bigr)\ \cup\operatorname{supp}g .
\]
Here we take the distance to the empty set to be infinity. For $x\notin E$, the equality $V_j=p_s$ holds at $x$ and all four neighbours, and $x$ is unpinned, so $b(x)+\Delta V_j(x)=c_s(x)$. We need the one-step enlargement because a change at even one neighbour could alter the residual where $V_j(x)=p_s(x)$.

If $c_s$ has a wall, the correction in \eqref{eq:layers-comparison} vanishes off one rational strip, and hence, on the part of $W$ outside the strip where $V_j=p_s$, we have $p_s=V_j\le V_\ell\le p_s$ at every future stage. This gives the asserted termination.

If $c_s$ has no wall, put $K=K(c_s)$ and $W'=W\cap K$. On intersecting the bound on the support of the correction with $W$, we find by \eqref{eq:layers-intersection} that the correction there lies within a fixed distance of $W'$. When $W'$ is a line, a ray or a point, this entire
neighbourhood fits in one finite-width rational strip and the same
termination argument applies. If $W'$ has interior, the points of $W\setminus W'$ outside the boundary collar of the smaller cone are beyond the correction, and hence the discarded region retains the value $p_s$ apart from the old and new collars and the finite exceptions.

It remains to determine $V_{j+1}$ inside $W'$. Suppose first that all occupied sites of $D_{j+1}$ in $W$ stay within a bounded distance of $E$. Those in $W'$ must then lie in a bounded collar of $\partial W'$ or in a finite set, since a point of $W'$ far from its boundary is at least as far from $W^c$, and the other parts of $E$ are a collar of $\partial W$ or bounded. Away from the collar and the finite set, the increment vanishes and
$V_{j+1}=V_j=p_s$, so we record $s_{j+1}=s$ even when the increment is empty. In particular, if $U(c_s)=\varnothing$, every site sufficiently far from $E$ lies in a finite protecting fort disjoint from the pins and all changes of medium, so these sites stay vacant and the increment necessarily satisfies the bounded-distance condition.

In the other case $\operatorname{supp}D_{j+1}$ contains sites in $W$ arbitrarily far from $E$. To supply a disk of radius $R$ at depth $R_{\rm deep}$, take $r=\max(1,\lceil R\rceil)$ as the radius of the square to be enclosed, and apply Theorem~\ref{thm:penetration} with this $r$ and table $c_s$. We can now choose an occupied site farther than $R_{\rm deep}+R+\sqrt2\,R(c_s,r)$ from $E$. The whole square of radius
$R(c_s,r)$ about the chosen site is homogeneous and source-free, so the theorem gives an
occupied cycle in that square enclosing a lattice square of radius
$r$. By convexity the interior of the cycle lies in the original square, and each enclosed component of vacant sites is finite and contains every vacant neighbour of its sites. Since closure bounds the number of occupied neighbours by $3-c_s(x)$ at each site $x$ of the component, the component is a finite $c_s$-fort. Every $U(c_s)$ site in the enclosed disk of radius $R$ is therefore occupied, and its centre has the required clearance because it lies inside the original square, even if it differs from the occupied site to which we applied the theorem.

The disk hypothesis of Lemma~\ref{lem:transfer} now holds for every $R,R_{\rm deep}$, so $D_{j+1}=\mathbf1_{U(c_s)}$ inside $W'$ away from its edge collar and a finite set. Adding this increment to $V_j=p_s$ gives $p_{s+1}$ there by \eqref{eq:phases}, and we record $s_{j+1}=s+1$. In either continuing case a deep point of $W'$ avoids every previous boundary collar, and the equalities on previously discarded regions persist. The induction therefore also covers the case of a repeated cone.
\end{proof}

\subsection{Recovering the count on the strips}
The induction fixes the field outside finitely many strips, so it remains to recover the counts on their ends. For one such end, fix the true central values and consider all fillings that satisfy the height and pin inequalities. The smallest count that any of these fillings can assign to a given site will be its true count. We use the central values here to prove eventual periodicity, while the decision procedure below tests the count at any specified site without requiring those values as input.

\begin{lemma}[Least labels on a strip end]\label{lem:strip-splicing}
Let $V=C_b(g)$, $0\le V\le k$. Fix its true labels on a finite centre
containing the pins and outside finitely many disjoint rational strip
ends. Suppose that no nearest-neighbour stencil meets variable sites of
two ends, and that the fixed boundary data are ultimately periodic along
each end. Here the boundary data comprise the fixed labels in every
stencil meeting that end. This uses at most two layers of fixed sites:
a fixed centre adjacent to a variable site also reads its other
neighbours. Then $V$ is ultimately periodic on each end.
\end{lemma}
\begin{proof}
We describe the possible fillings of one end and then use leastness to
select its labels. After moving any finite initial irregular portion into the centre, choose an integer translation $t$ along the
end that preserves
its geometry, the fixed exterior data and the coefficients of the table.
Outside its initial interface the end is the disjoint union of the translates, by $nt$ for $n\ge0$, of a finite cross-section $S_0$. Taking one representative per $\mathbb Zt$-orbit in a transverse slab of one longitudinal period, we obtain as our finite alphabet the maps $S_0\to\{0,\ldots,k\}$ that label the cross-section.

An infinite word in this alphabet labels the end, and to test the resulting filling we impose the height inequality both at each variable site and at every fixed site with a variable neighbour, along with domination of $g$. Each stencil reads only a bounded number of consecutive cross-sections. Indeed, since the cross-section is finite and the checks are translation invariant away from the interface, we can choose an integer $d_{\rm win}$ so that the $2d_{\rm win}+1$ sections about each section contain every variable label read by checks anchored there. A state of the window
graph records $2d_{\rm win}$ successive letters, and we allow a shift by one
letter when the completed window passes all checks at its
central section. The initial states (or a finite initial path) check every
interface stencil using the prescribed centre and the first finitely
many letters. Farther out the checks repeat, so infinite paths give exactly the compatible fillings. Since the graph is finite, a
state admits an
infinite continuation precisely when it can reach a directed cycle.

Fix an offset in $S_0$ and a proposed upper bound $\beta_{\rm mark}$ on its label in section $n$. To decide whether some admissible filling meets the bound, we use a unary regular test on $n$ in which a finite automaton follows a length-$n$ prefix, tests the bound in the marked window and checks whether the terminal state can reach a cycle. We may
incorporate a fixed finite window delay in the state and check the finitely many interface positions separately.
If the true value is at most $\beta_{\rm mark}$, the actual labels give an accepted filling. Conversely, we may splice any accepted filling into the true field on this end, since the checks cover every inequality that changes, including those at fixed sites incident to the end, and no stencil involves another variable end. The spliced field is therefore admissible for $(b,g)$ and bounds $V$ from above at the marked site, which proves that the test holds exactly when $V$ satisfies the proposed bound there. Its language is unary and regular, hence ultimately periodic since the state subsets
reachable after $n$ letters eventually
repeat. There are only finitely many offsets and label bounds, so we obtain a common eventual period for the end.
\end{proof}

\begin{proof}[Proof of Theorem~\ref{thm:layers}]
Apply Proposition~\ref{prop:wave-invariant} until the induction terminates or reaches stage $k$, with termination at stage zero for the zero input. Since there are at most $k$ refinements, we may take the largest of their collar widths and the union of their finite exceptional sets, adding just one extra strip if the induction terminates at a wall or at an intersection of dimension at most one. Extend
each edge collar along its full supporting line and combine parallel
strips into wider ones. Two nonparallel strips have bounded intersection even after a two-step enlargement, so we can enclose all these intersections, exceptions and pins in a finite centre and enlarge it until only separate one-ended strips remain and no stencil meets variable sites of two ends.

To prove that the boundary data just outside an end are ultimately periodic along it, we need only consider the finitely many
transverse offsets in the fixed
neighbour collar modulo longitudinal translation. In this two-step collar each longitudinal line stays in one prescribed sector past its last intersection with a nonparallel boundary, since a boundary parallel to the line cannot change the sector along it. At each offset the boundary values beyond the centre thus come from one fixed periodic table, as required by Lemma~\ref{lem:strip-splicing}. On the lattice we can give the strip inequalities integer bounds, since a primitive
integer normal takes only integer values there. The
finite centre, the rational sectors with their periodic tables and the
ultimately periodic ends are all Presburger definable, so together they define the graph of $V$.

To decide whether the count at a specified site is at most a given bound, enumerate descriptions of bounded nonnegative Presburger fields and test each candidate in Presburger arithmetic for the height inequality, domination of $g$ and the proposed bound at that site. In parallel, search finite closure histories for a count exceeding the bound. Such a history certifies failure, while an admissible field within the bound at the chosen site certifies success, and whenever the bound holds, $V$ itself occurs in the enumeration. Testing the finitely many
labels $0,\ldots,k$ therefore computes the count without advance knowledge of
the realized cones, their widths or their eventual periods. This also
proves Theorem~\ref{thm:structure}.
\end{proof}

\begin{corollary}[The final height tables]\label{cor:physical-phases}
Let $H=H_{\rm per}+\sigma$, with $H_{\rm per}$ nonnegative and doubly periodic and $\sigma$ a nonnegative integer addition of finite support. Suppose its odometer is finite at every site. Let $u_{\rm per}$ and $b$ be the lifted torus counts and final heights for $H_{\rm per}$. Put $g=u_{b+\sigma}\mathbf1_{D_\sigma}$, and take the cones $W_h$ and indices $s_h$ of Theorem~\ref{thm:layers} for $C_b(g)$. On $W_h\setminus W_{h+1}$ one has
\[
             u_H=u_{\rm per}+p_{s_h},\qquad H+\Delta u_H=c_{s_h},
\]
apart from a finite set and finitely many rational strips of bounded width. The same identities hold on the innermost cone with its own index. The sequence $(c_i)_{i\ge0}$ is computable from $b$.
\end{corollary}
\begin{proof}
By the torus reduction in Section~\ref{sec:counts} we have $u_H=u_{\rm per}+C_b(g)$, and the count identity on each indicated region follows from Theorem~\ref{thm:layers}. Include the sources in the finite exceptional set, and enlarge that set and the strips by one lattice step. Each added row along a strip end eventually belongs to a single cone region, so its counts are periodic there. At each remaining site the five counts in the Laplacian agree with the same periodic count table, so the height there is $H_{\rm per}+\Delta(u_{\rm per}+p_{s_h})=b+\Delta p_{s_h}=c_{s_h}$. Proposition~\ref{prop:finite-forts} computes the successive tables in~\eqref{eq:phases} from $b$.
\end{proof}

\section{Examples and extensions}\label{sec:examples}

We can determine the toppling count at every site in each of the following two examples, although the second waves have quite different shapes. On the periodic mesh the second wave fills a horizontal strip, while on the other background it has the staircase shape of Figure~\ref{fig:wedges}. We then return to finite modifications of the background.

\paragraph{One grain on a periodic mesh.}
\begin{figure}[htbp]
\centering
\DukeFigure{Two lattice plots show the same mesh of period eight. In the initial pile, single columns cross horizontal bands three rows wide. The mesh has height three and its gaps are empty. The source lies on the bottom row of the central band. In the count plot, all three rows of that band topple twice. Every other mesh site topples once and the gaps stay still.}{%
\includegraphics[width=.94\linewidth]{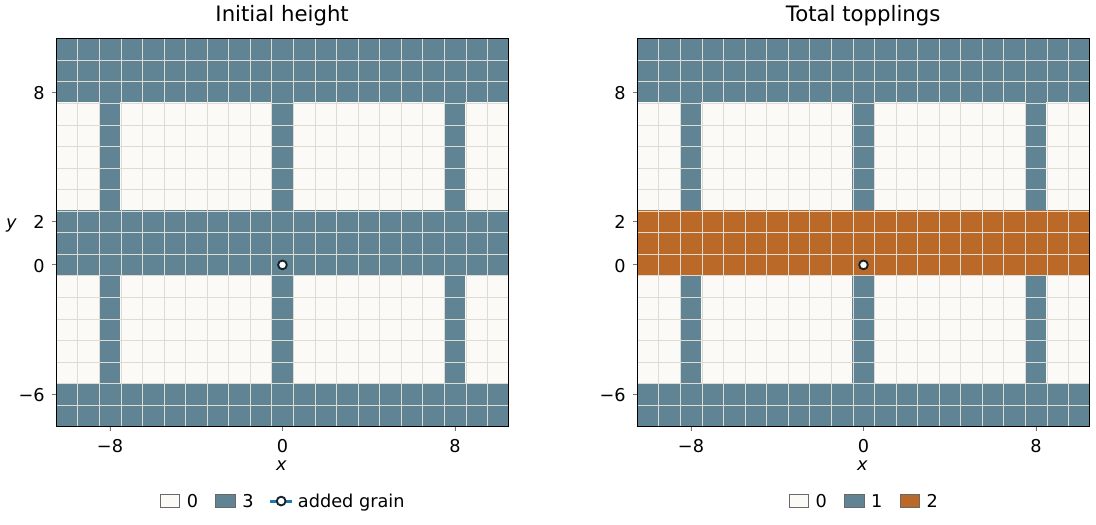}}
\caption{One grain on a mesh of period eight in both directions. The left panel gives the initial background and marks the source. The right panel gives the exact counts. Every mesh site topples and the sites of one three-row strip topple twice. Formula~\eqref{eq:mesh} gives the counts on the whole lattice.}
\label{fig:mesh}
\end{figure}
For $L\ge8$, take the mesh and the band through its origin to be
\[
 \begin{aligned}
 M&=\{(x,y): x\equiv0\pmod L\ \text{or}\ y\equiv0,1,2\pmod L\},\\
 \Sigma&=\{(x,y):0\le y\le2\}.
 \end{aligned}
\]
Give height three to the mesh $M$ and zero to its complement, and add one grain at the origin. The resulting odometer is
\begin{equation}
                  u=\mathbf1_M+\mathbf1_\Sigma .
 \label{eq:mesh}
\end{equation}
In particular, each mesh site topples and the second topplings occupy precisely the one band through the source.

\begin{proof}[Proof of \eqref{eq:mesh}]
Since the origin is initially unstable, we can topple each site of a finite connected subset of $M$ containing the origin by following a spanning tree rooted there, with each parent toppling before its children. Every new site then receives a grain from its parent, which gives the lower count $\mathbf1_M$. To compute the residual table $c=3\mathbf1_M+\Delta\mathbf1_M$, write $\deg_M(x)$ for the number of neighbours of $x$ in $M$. The new height is $\deg_M(x)-1$ on $M$ and $\deg_M(x)$ elsewhere. Since $L\ge8$, a site outside $M$ has at most one neighbour on a vertical mesh line and at most one in a horizontal mesh band. These bounds, together with the degrees on the mesh, give $0\le c\le3$.

The row $y=1$ has residual height three, while on $y=0,2$ the residual is three at the crossings $x\equiv0\pmod L$ and two between crossings. Starting from $c+\mathbf1_{\{0\}}$ we may therefore topple the origin and then $(0,1)$, from which first topplings spread along any prescribed finite interval of row $1$ through $(0,1)$, after which $(0,2)$ can topple. On each outer row we can extend the interval from its crossing at $x=0$, since each new site receives one grain from row $1$ and one from its predecessor on the same outer row.

To realize any such word in the original pile, first collect the mesh sites that occur in the word together with the mesh neighbours of its sites. This finite set lies in a finite connected subset of $M$ containing the origin, on which we can play the spanning-tree word. Each site in the second word now has exactly the first-wave contributions it had in $c+\mathbf1_{\{0\}}$, so we can append it and obtain the right-hand side of \eqref{eq:mesh} as a pointwise lower bound.

Finally, $\Delta\mathbf1_\Sigma$ equals $-1$ on $y=0,2$, equals $1$ on $y=-1,3$ and vanishes elsewhere. On either of these latter rows a site off a vertical mesh line has at most two neighbours in $M$, and a site on a vertical line has only its two vertical neighbours in $M$, so $c\le2$ on both rows. Since the added grain is at the origin, on one of the lowered rows, $c+\mathbf1_{\{0\}}+\Delta\mathbf1_\Sigma\le3$ everywhere and Lemma~\ref{lem:least} gives the opposite bound.
\end{proof}

\begin{example}[A plane followed by a wedge]\label{ex:plane-wedge}
The rows of the background, starting from row zero, are $(3,3,3)$, $(3,0,0)$, $(3,2,3)$ and $(3,2,1)$. Add four grains at the empty site $s=(2,1)$. The full rows and columns of threes carry the first wave across the plane. Every pair of adjacent empty sites except the pair containing the source survives it. Write $p_1$ for the indicator of the complement of the two empty residues. The rows of $c_1=b+\Delta p_1$ are
\[
 (3,2,2),\quad(1,3,3),\quad(3,1,2),\quad(3,2,1).
\]
The second wave follows a staircase. In the four rows $4,3,2,1$ take the respective intervals $[3,3],[3,3],[2,3],[1,5]$. To obtain the block $Q_k$, $k\ge0$, move these rows down by $4k$ and extend each interval by $3k$ at each end. Put $W=\bigcup_{k\ge0}Q_k$. The exact odometer is
\[
                 u_H=p_1+\mathbf1_W+\mathbf1_{\{s\}} .
\]
\end{example}

\begin{proof}
To check that the displayed field $F$ bounds the odometer, we compute the heights it predicts and obtain
\[
            H+\Delta F=c_1+\Delta\mathbf1_W+\mathbf1_{N(s)}.
\]
The intervals defining $W$ grow wider as we pass to each lower block. On $W$ we have $\Delta\mathbf1_W\le0$, while outside a row interval $[L,R]$ a site can receive only from the row below and from a horizontal neighbour. Only the sites at $L-1,R+1$ receive grains, together with the site at $R+2$ when $y\equiv2\pmod4$, and each reaches height three. Indeed, on a row of residue two these sites start at heights $1,1,2$ and gain $2,2,1$ grains, respectively, while on rows of residues $0,3,1$ the gains at the left and right sites are $(1,1),(2,1),(2,2)$, respectively. Just above the top row, $(3,5)$ receives one grain and reaches height two. Including the last term in the display gives final heights $2,2,1,3$ at the east, west, north and south neighbours of $s$. These heights show that $F$ is a stabilizing bound, and the same calculation shows that $W$ is binary closed on $c_1$.

Once we topple $s$ and then $(2,0)$, we can reach the whole connected grid of threes along finite paths. In rows $y\equiv2\pmod4$ the sites $x\equiv2\pmod3$ enter from a grid column, followed by those with $x\equiv1$ from both sides. On rows $y\equiv3$ the sites with $x\equiv1$ enter from above and below, and those with $x\equiv2$ also have a grid neighbour. The site $r=(1,1)$ now has four occupied neighbours, while every other horizontal pair of empty sites protects itself as long as each site may topple only once. We therefore obtain the first-wave count $G=p_1+\mathbf1_{\{r,s\}}$, with a finite history for each site claimed to be reachable.

The remaining count $V=u_H-G$ is nonnegative and its height table is $h=H+\Delta G$, with $h(s)=4$, so $V(s)\ge1$. If $V(x)=0$, stability gives $h(x)+|N(x)\cap\{V\ge1\}|\le3$. Consequently binary growth from $s$ with threshold $4-h(x)$ reaches only sites of positive remaining count. Of the two finite computations below, the first starts this growth at the source and the second carries it from one block to the next. In the first we omit $r$ from both the domain and the target.
\[
\begin{array}{c|c|c|c|c}
 \text{table}&\text{seed}&\text{domain}&\text{target}&\text{rounds}\\ \hline
 h&\{s\}&Q_0\cup\cdots\cup Q_3&Q_0\cup Q_1\cup Q_2&33\\
 c_1&Q_2&Q_2\cup Q_3\cup Q_4&Q_3&17
\end{array}
\]
To repeat either computation, start with the indicated seed and at each round adjoin each site of the domain whose current number of occupied neighbours plus its table entry is at least four. In the first computation the occupied set after 33 rounds has 141 sites and contains all 98 target sites, while the second computation gives 205 occupied sites and contains all 81 target sites.

The second history stays in $y\le-4$, where $h=c_1$, so translating it by either period $(\pm3,-4)$ preserves every activation. For $k\ge2$ the two translates of $Q_k$ overlap on each row and cover $Q_{k+1}$. Given a history from $Q_k$ to $Q_{k+1}$, we therefore obtain one from $Q_{k+1}$ to $Q_{k+2}$ by playing both translates and skipping sites already occupied. It follows by induction that $V\ge\mathbf1_{W\setminus\{r\}}$ and hence, on adding back $G$, that $u_H\ge F$. The upper bound already proved therefore gives equality, with second-wave support $W\setminus\{r\}$.
\end{proof}

On $b$ the zero pairs are finite forts, while growth from the origin reaches the entire grid, in particular $(3,0)$ and $(0,4)$, and then every site with $p_1=1$. A fort through any such residue could be translated away from the origin and would still meet this closure, so $J(b)$ consists precisely of the two empty residues. On $c_1$ the closure of $Q_2$ lies in $W$ and contains all lower blocks, whose union in turn contains arbitrarily large disks. It follows that $U(c_1)=\Z^2$ and $c_2=c_1$. Since neither closure lies in a strip, Proposition~\ref{thm:wall} rules out a wall in either table. Theorem~\ref{thm:cone} gives $K(b)=\mathbb R^2$ and $K(c_1)$ spanned by $(-3,-4),(3,-4)$, with opening angle $2\arctan(3/4)$. The two bulk counts of Theorem~\ref{thm:layers} are $p_1$ outside this cone and $p_1+1$ inside, so their residual height tables agree. Defects nevertheless occur arbitrarily far along each edge. At $(3\pm3k,4-4k)$, $k\ge2$, the height differs from $c_1$ by $-2$, and the next site horizontally outward has difference $+1$.

For the grid seed on $b$ the closure is exactly $\{p_1=1\}$, since every zero pair remains protected. With the thirteen-site disk $B_2(0)\cap\Z^2$ as seed on $c_1$, Theorem~\ref{thm:cone} gives agreement with the downward cone away from a finite set and strips about its edges. The nineteen-round computation following Proposition~\ref{prop:finite-collar} verifies its hypotheses for this disk, so the closure contains every lattice site of the cone, including both boundary rays.

\begin{corollary}[Changes of both signs on a stable background]\label{cor:holes}
Vertex prediction is decidable for any nonnegative initial configuration agreeing outside a finite set with a stable periodic table $b$, allowing finite additions and removals.
\end{corollary}
\begin{proof}
Put $d=\min(H,b)$, $L=\{x:d(x)<b(x)\}$ and $\rho=H-d$. The table $d$ is stable and $L$ and $\operatorname{supp}\rho$ are finite. We first prove that the graph of $C_d(g)$ is Presburger for every finitely supported pin pattern $g$. Write $g_j=\min(g,j)$ and $V_j=C_d(g_j)$ for $0\le j\le k=\max g$. The constant $j$ bounds $V_j$, and $V_j+1$ is admissible for the next cap, so $0\le V_{j+1}-V_j\le1$. On $S_{j+1}=\{g\ge j+1\}$ we have $V_j=j$, while elsewhere $V_j\ge g_{j+1}$. Subtracting $V_j$ from $V_{j+1}$, and conversely lifting a residual solution by $V_j$, shows that the increment is the indicator of $\mathcal B_{d+\Delta V_j}(S_{j+1})$.

Use the phases $p_i,c_i$ of the periodic table $b$. For every $i$ the field $F_i=p_i+C_{c_i}((g-p_i)_+)$ dominates $g$ and satisfies $b+\Delta F_i\le3$. Since $d\le b$, the same field bounds \emph{every} $V_\ell$. Start with $V_0=p_0=0$ on the plane. Suppose the current equality is $V_j=p_s$ on $W$ away from a collar of width $\omega$ and a finite set $E_{\rm fin}$. For this wave take
\[
 E=W^c\ \cup\ \{x:\operatorname{dist}(x,\partial W)\le\omega+1\}
 \ \cup\ \big((E_{\rm fin}\cup L)+B_1(0)\big)\ \cup\operatorname{supp}g .
\]
Off $E$ the centre has $d(x)=b(x)$ and its whole stencil has $V_j=p_s$, so the rule is exactly $c_s$ and there are no seeds. The lowered sites may be included anew in this finite enlargement at each stage.

Wherever $V_j=p_s$ and $F_s-p_s$ vanishes, we have $p_s=V_j\le V_\ell\le F_s=p_s$ for $j\le\ell\le k$. Thus all later caps retain the value on every discarded region of Proposition~\ref{prop:wave-invariant}. For a wall the correction is confined to one strip by Proposition~\ref{thm:wall}, while without a wall it is confined to a neighbourhood of $K(c_s)$ by Theorem~\ref{thm:cone}. Its part in $W$ is therefore confined to one strip if $W'=W\cap K(c_s)$ has dimension at most one, and otherwise we need only determine the new phase on $W'$. If the occupied increment in $W$ stays at bounded distance from $E$, it misses $W'$ away from its boundary collar and a finite set, and the phase there stays $p_s$. If it reaches arbitrarily far from $E$, the homogeneous, seed-free squares of Theorem~\ref{thm:penetration} give occupied circuits enclosing disks of any prescribed radius and clearance. Every enclosed vacant component is a finite $c_s$-fort, so all $U(c_s)$-sites of each such disk are supplied. When $U(c_s)$ is empty, uniform finite protecting forts already exclude this deep case. Otherwise the hypotheses of Lemma~\ref{lem:transfer} hold with the enlarged set $E$, and the increment agrees with $\mathbf1_{U(c_s)}$ on the interior region away from its collar and a finite set. The new phase is consequently $p_{s+1}$, completing the induction.

After at most $k$ stages put $L$ and its neighbours in the finite centre along with the pins and the intersections of the enlarged strips. Fix the true labels there and off the strip ends. The fixed labels in the two layers read by stencils along each end are eventually periodic, as in the proof of Theorem~\ref{thm:layers}. In the finite interface checks use the actual heights $d$, which agree with $b$ on each remote end. An accepted filling in Lemma~\ref{lem:strip-splicing} then splices to a globally admissible field for $(d,g)$, including at every lowered site, so leastness identifies its unary test with the true label bound. This gives the eventual periods on the ends and hence a Presburger graph for $C_d(g)$.

Now suppose $u_H(q)<a$. Finiteness passes to neighbours and hence to the whole lattice, as in Proposition~\ref{prop:source}. Prescribe $g=u_H\mathbf1_{\operatorname{supp}\rho}$. Since $\rho\ge0$, the field $u_H$ is admissible for $(d,g)$, so $C_d(g)\le u_H$ with equality at the sources. At each source the central count is therefore unchanged while its neighbours' counts can only decrease, and off the sources $H=d$. It follows that $C_d(g)$ stabilizes $H$, whence least action gives $C_d(g)=u_H$. This also covers the empty source set with $g=0$. The bounded Presburger field just obtained certifies a negative answer on the given, Presburger-definable input $H$, while a positive answer has a finite legal witness. The two searches of Section~\ref{sec:counts} decide the query.
\end{proof}

A removal from an initially unstable periodic pile can behave differently. Put four grains at the even sites of the checkerboard and none at the odd sites, then remove one grain from the origin. The exact counts are
\begin{equation}
             u(x)=\left\lfloor d_1(x,0)/2\right\rfloor,
             \qquad d_1(x,0)=\|x\|_1 .
 \label{eq:checker}
\end{equation}
For the upper bound take the right-hand side as $F$. At a noncentral even site an inward step reduces $F$ by one and an outward step preserves it, while at an odd site the outward steps increase $F$ by one and the inward steps preserve it. This gives height three at the noncentral sites of either coordinate axis and height two off the axes. The origin retains its initial three, so $H+\Delta F\le3$. For the lower bound we use the undeleted checkerboard, where the even sites topple in every odd parallel round and the odd sites in every even round. At distance $d_1(x,0)\ge1$ the first $d_1(x,0)-1$ rounds at $x$ are independent of the removal by the finite-history argument of Section~\ref{sec:counts}. Since those rounds already give $\lfloor d_1(x,0)/2\rfloor$ topplings, the upper and lower bounds agree, proving \eqref{eq:checker}. Although the origin stays silent, no bounded field can dominate this odometer.

\begin{corollary}[Periodic integer heights]\label{cor:debt}
The threshold decision of Corollary~\ref{thm:vertex} holds when the periodic initial table has arbitrary integer heights and the finitely supported addition is nonnegative.
\end{corollary}
\begin{proof}
Write $H=H_{\rm per}+\sigma$. Until a torus site $x$ first topples it can only receive grains, and after each legal toppling it retains at least zero. Its height therefore stays at least $\min(0,H_{\rm per}(x))$, so conservation leaves only finitely many configurations on the torus. If an unstable state repeats, the counts during the cycle form a nonzero harmonic function on the connected torus and are therefore a positive constant. The lifted rounds reach every finite threshold, and each finite history witnessing this remains legal after the addition of $\sigma$. Otherwise the torus stabilizes with periodic counts $u_{\rm per}$ at a table $b=H_{\rm per}+\Delta u_{\rm per}\le3$.

To follow the phases from this integer table, consider first what protects a vacant site. In any phase $c\le3$ the site remains vacant if at most $3-c(x)$ of its four neighbours are occupied, so the ordinary fort quota is $h(x)=\max(0,c(x)+1)$. A site of negative height can enter only as a seed, and its singleton is a fort, so it belongs to $J(c)$. In the game of Proposition~\ref{prop:finite-forts}, a zero quota gives a safe loop of zero displacement. The sites reachable under a bounded defensive strategy form a finite fort, since they contain every offered neighbour at positive quota and the fort condition is empty at zero quota. Conversely, a finite fort supplies the required offers at positive quota and the safe loop at zero quota, so the same initial-credit test computes $J(c)$ and the protecting forts.

These forts also bound the heights in the next phase. At $x\in J(c)$ the new height is $c(x)+|N(x)\cap U(c)|$, which lies between $c(x)$ and three by protection. At $x\in U(c)$ we already know that $c(x)\ge0$, and there can be at most $c(x)$ neighbours in $J(c)$, for otherwise adjoining $x$ to the union of their finite forts would give a finite fort through $x$ itself. Hence the new height $c(x)-|N(x)\cap J(c)|$ lies between zero and $c(x)$, and induction bounds every phase table between $\min(0,\min b)$ and three.

To apply the translating-seed theorem, put $\bar c=\max(c,0)$, $M=\{x:c(x)<0\}$ and $A=\mathcal B_c(S)$. Raising a negative height to zero allows a site in $M\setminus S$ to enter only after all four of its neighbours are occupied, by which time its entry can help no further neighbour. More precisely,
\[
 \mathcal B_{\bar c}(S)
   = A\ \cup\ \{x\in M:N(x)\subseteq A\}.
\]
The left side contains $A$ by monotonicity and therefore contains every extra site on the right. Conversely, each extra site has all four neighbours in $A$, so a site outside the right side sees exactly the same occupied neighbours as it did in $A$. If it lies outside $M$, closedness of $A$ prevents entry, while if it lies in $M$, at least one neighbour is missing. This proves the identity and recovers $A$ as the union of $\mathcal B_{\bar c}(S)\setminus M$ and $M\cap S$. Thus the Presburger description in Corollary~\ref{cor:binary-definable} for the ordinary table $\bar c$ also gives one for the signed table $c$. For a translating seed the hypothesis $S+t\subseteq A$ likewise implies $S+t\subseteq\mathcal B_{\bar c}(S)$, so Proposition~\ref{thm:translate} applies on its stated nonnegative domain. The \hyperlink{negative-site-game}{seed test before the safe move} in Appendix~\ref{sec:game} gives the equivalent direct game rule.

For the geometric decomposition in Proposition~\ref{thm:binary} we work on $A$ itself. Every nonseed activation has an earlier occupied neighbour, so tracing its predecessors gives a path to a seed. Each vacant component enclosed by an occupied circuit is a fort by the quota above, so every enclosed site of $U(c)$ is occupied. The separator cuts and replays preserve the four-neighbour tests, and the finite protecting forts keep $A\cap J(c)$ finite for finite $S$. The same ancestry, finite replay and closedness test give wall extraction in Proposition~\ref{thm:wall}. For confinement, each closed front $A$ satisfies $c+\Delta\mathbf1_A\le3$, at an occupied site because $\Delta\mathbf1_A\le0$ and at a vacant site by closedness. Separating the transition strips lets this inequality bound a stack of any finite pin height.

Within $U=U(c)$ the relative-fort quota at $x$ is $\max(0,|N(x)\cap U|-(3-c(x)))$, counting physical incidences as in \eqref{eq:relative-fort}. Seeds in $U$ cannot enter $J(c)$, since its protecting forts miss them. Thus the difference inequalities for the normals in Theorem~\ref{thm:cone} use precisely this quota, and attaching the bounded protecting forts on $J(c)$ turns a relative fort into the ordinary fort required for Lemma~\ref{lem:cone-front}. A relative fort is also what would remain if a seeded open halfplane in $U$ failed to occupy its target in Lemma~\ref{lem:motion}. Thus in the unobstructed directions each target has a finite derivation within $U$, where every height is nonnegative, and the disk-motion and cone arguments apply.

For local penetration, a first entry into the seed-free square of Theorem~\ref{thm:penetration} must still have an occupied predecessor. Cutting its history to the square gives the same boundary inputs, so the reproduction and wall assertions above give the two-separator bound, and counting descendants gives the enclosing circuit. For transfer to an edge, Lemma~\ref{lem:halfplane-replay} retains the required neighbours of each event. Lemma~\ref{lem:transfer} can therefore use the same disk motions and supplied contacts even in the presence of negative sites.

For finite pins $g$, the constant $k=\max g$ still bounds $C_b(g)$. At cap $j$ the binary residual is $b+\Delta V_j\le3$, and a negative residual site can only be occupied if it is a seed. The bound \eqref{eq:layers-comparison} follows from $c_i=b+\Delta p_i$ as before. Thus Proposition~\ref{prop:wave-invariant} fixes the discarded sectors and the terminating strip by the wall and cone bounds, and on the retained cone either the increment stays in its collar and finite exceptions or penetration and edge transfer supply the next phase. Lemma~\ref{lem:strip-splicing} only tests $b+\Delta F\le3$ on neighbouring labels in $\{0,\ldots,k\}$, including at the fixed neighbours of the variable sites. Its finite-state test and leastness therefore give eventual periods on the ends and a Presburger graph for $C_b(g)$.

It remains to recover the counts for the physical addition. If $u_H(q)<a$, then a neighbour that toppled infinitely often would eventually make $q$ unstable after its count had settled, whatever its initial height. Finiteness therefore passes to each neighbour and, by connectedness, to every site. Monotonicity gives $u_{\rm per}\le u_H$, so $u_H-u_{\rm per}$ stabilizes $b+\sigma$ and least action yields $v=u_{b+\sigma}\le u_H-u_{\rm per}$. Conversely, adding $u_{\rm per}$ to $v$ gives a stabilizing bound for $H$, and the two comparisons give $u_H=u_{\rm per}+v$. As in the preceding corollary, prescription of $v$ on $\operatorname{supp}\sigma$ gives $v=C_b(v\mathbf1_{\operatorname{supp}\sigma})$, with $v=0$ if the support is empty. The bounded periodic-plus-Presburger sum therefore supplies the negative certificate in Section~\ref{sec:counts}, while finite legal histories supply all positive witnesses.
\end{proof}

\section{Questions}\label{sec:questions}

One grain added at $(1,0)$ to the six-site table of Example~\ref{ex:proper-halfplane} makes infinitely many sites topple, each just once, whereas two grains added at the same site on the original table make every site topple infinitely often. For each given $q$ and $a\ge1$, Corollary~\ref{thm:vertex} detects at least $a$ topplings at $q$ in this second pile. The question is whether, given an arbitrary periodic pile, a finite addition and a site $q$, we can decide whether the answer is yes for every $a$.

Proposition~\ref{prop:zero-site} gives a search that terminates whenever the pile stabilizes pointwise. If every exploding input had a finite witness recognizable by an algorithm, searching for such a witness in parallel would decide the question. Explosion here refers to the given pile and addition, whereas a background is called explosive if some finite addition makes it explode~\cite{FLP}.

In the six-site period cell the even and odd columns have heights $(3,3)$, $(2,3)$ and $(3,0)$ on rows $y\equiv0,1,2\pmod3$, respectively. After the one-grain addition, the sites that topple are precisely those in $y\ge0$ and the even-column sites on $y=-1$. These same sites form the first wave after the two-grain addition, and each succeeding wave extends three rows farther down.

\begin{example}[An explosion with a moving front]\label{ex:moving-front}
Add two grains at $s=(1,0)$ on the table $b$ of Example~\ref{ex:proper-halfplane}. The pile explodes. In wave $j$ the source fires once and is held while the other sites relax. A site belongs to the wave if it fires in a finite legal play with this restriction. Its support is
\[
 A_j=\{(x,y):y\ge Y_j\}\cup\{(2i,Y_j-1):i\in\Z\},\qquad Y_j=-3(j-1).
\]
\end{example}
\begin{proof}
Put $F_m=\sum_{j=1}^m\mathbf1_{A_j}$ and $c_m=b+2\mathbf1_{\{s\}}+\Delta F_m$. On rows $Y_j,Y_j-1,Y_j-2$ the even and odd values of $\Delta\mathbf1_{A_j}$ are respectively $(0,-1),(-3,3),(1,0)$, by counting neighbours, and the Laplacian vanishes elsewhere. Since these triples of rows are disjoint, for $0\le q<m$ the rows $-3q,-3q-1,-3q-2$ of $c_m$ read $(3,2),(0,3),(3,3)$, except that $c_m(s)=4$ for $m\ge1$. On all other rows the table agrees with $b$, with the initial addition still present at $m=0$.

Begin by firing $s$ and $(1,1)$, so that both rows $0,1$ have fired in one odd column. From any such column fire the next even column in row order $0,1$ and then the next odd column in order $1,0$. We can proceed this way in either direction and use Example~\ref{ex:proper-halfplane} above row one. From row $-3q$ in each altered triple, fire successively the odd sites one row below, the odd and then even sites two rows below, and the remaining even sites one row below, now supplied on all four sides. In row $-3q-3$ the even sites can then fire from above and the odd sites from above and the side. At the new front the even sites of row $-3m-1$ fire from above. To obtain a finite word for a target in any of these rows, concatenate the finite histories of its required neighbours and skip sites already fired. Each site has then received the grains it needs before it first fires, so induction through finitely many rows gives the required word.

For the upper bound write $D=\mathbf1_{A_{m+1}}$. Since the held source can fire only once and $D(s)=1$, a first proposed excess must occur elsewhere. At such a site the central count would equal $D(x)$ and each neighbouring count would be at most its value in $D$. The height would therefore be at most $c_m(x)+\Delta D(x)=c_{m+1}(x)\le3$, which proves the wave identity. If the ordinary odometer $u$ were pointwise finite, $u\ge F_m$ would make $u-F_m$ a stabilizing bound for $c_m$. As every finite word just constructed is legal from $c_m$, this bound would also give $u-F_m\ge D$. Induction from $F_0=0$ thus gives $u(s)\ge m$ for every $m$.
\end{proof}

\begin{remark}[A timetable for topplings]\label{rem:legal-timetable}
At each site $x$, let the firing indices form an initial segment of the positive integers, possibly empty or infinite. Assign them strictly increasing positive integer times $T(x,k)$. The timetable is legal if at every listed event
\[
 H(x)+\sum_{y\sim x}\#\{j:T(y,j)<T(x,k)\}\ge4k .
\]
An event at time $t$ has a finite past: retain events at $y$ through time $t-\|x-y\|_1$. This retains all earlier neighbouring events needed at each step, so time order gives a finite legal play as in Section~\ref{sec:counts}. Does every exploding input admit a legal Presburger timetable with an infinite list at some site? Both conditions are testable in Presburger arithmetic. With $P(y,j,t)$ denoting the presence of the $j$th firing of $y$ at a time strictly before $t$, its earlier count is the unique $l\ge0$ satisfying $(l=0\lor P(y,l,t))\land\neg P(y,l+1,t)$. An infinite list contains every positive index. An affirmative answer would decide pointwise stabilization by the two searches above.
\end{remark}

Can we decide whether the total number of topplings is finite? In the row example the pile stabilizes pointwise although one grain makes infinitely many sites topple once each. Both questions motivate Cairns's planar halting conjecture~\cite[Section~2.5]{CairnsVtwo}. Hough, Jerison and Levine~\cite{HJL} ask the related probabilistic question of whether, for a given law of the independent heights, the pile stabilizes almost surely.

Given a stable periodic table $b$ and finite pins $g$, can we construct
a Presburger formula for the entire graph of $C_b(g)$? We can compute
the periodic tables and their homogeneous cones by
Proposition~\ref{prop:finite-forts} and Section~\ref{sec:cones}. A first
question concerns an inner collar for just one of these cones. Let $c$
be a stable periodic table without a wall, with $U=U(c)\ne\varnothing$
and $K=K(c)$ a proper cone with interior. Take the seed disk from
Lemma~\ref{lem:transfer}, choosing an integer radius $R_\circ$ large enough for disk
motion on a closed interval of directions in the interior of $K$ and
for every disk of this radius to meet $U$. Given $c$ and such a radius,
put $S=U\cap B_{R_\circ}(0)$ and $A_\circ=\mathcal B_c(S)$. Can we
compute integers $h,M\ge0$ for which
\[
 \{x\in U\cap K:\operatorname{dist}(x,\partial K)>h,\ |x|>M\}
       \ \subseteq\ A_\circ\,?
\]
Disk motion makes this closure infinite, so Theorem~\ref{thm:cone}
gives the existence of both bounds.

For a pointed cone, a finite seed can supply an entire translate of the
cone once it reproduces along both edges and fills one fundamental cell
on the susceptible sites.

\begin{proposition}[A finite test for an inner collar]\label{prop:finite-collar}
Let $c$ be a stable periodic table, $U=U(c)$, and $P\subset\Z^2$ a
nonempty finite seed. Let $t_1,t_2$ be linearly independent lattice
periods of $c$, let $K$ be the closed cone they span with nonnegative
coefficients, and set $Q=[0,1)t_1+[0,1)t_2$. Suppose that, for some
$z\in\Z^2$, finite histories from $P$ reach every site of
\[
       (P+t_1)\ \cup\ (P+t_2)\ \cup\ \bigl(U\cap(z+Q)\bigr).
\]
Then every $c$-closed set containing $P$ contains $U\cap(z+K)$.
\end{proposition}
\begin{proof}
Write $A_P=\mathcal B_c(P)$. Since $c$ has period $t_i$ and
$P+t_i\subseteq A_P$, leastness gives
$A_P+t_i=\mathcal B_c(P+t_i)\subseteq A_P$ for $i=1,2$.
For $x\in U\cap(z+K)$ write $x-z=a_1t_1+a_2t_2$ with $a_i\ge0$
and put $m_i=\lfloor a_i\rfloor$. The lattice site
$r=x-m_1t_1-m_2t_2$ belongs to $z+Q$, and the periods of $c$ preserve
$U$, so $r\in U\cap(z+Q)\subseteq A_P$. Adding the periods back one
at a time gives $x\in A_P$, which is contained in every $c$-closed
set containing $P$.
\end{proof}

When $K=K(c)$, we may apply the test to any such $P\subseteq A_\circ$.
If $x\in K$ lies farther than $|z|$ from its boundary, the segment
from $x$ to $x-z$ stays in $K$, and hence $x\in z+K$. Thus
$h=\lceil|z|\rceil$ and $M=0$ suffice in the collar question above.

On the table $c_1$ of Example~\ref{ex:plane-wedge} we have $U=\Z^2$.
Take $P=B_2(0)\cap\Z^2$, $t_1=(-3,-4)$, $t_2=(3,-4)$ and $z=0$.
The two periods span $K(c_1)$, and their half-open cell $Q$ contains
the 24 lattice sites $(x,y)$ satisfying
\[
         0\le-4x-3y<24,\qquad 0\le4x-3y<24 .
\]
Starting from the thirteen sites of $P$, adjoin in each round every
new site whose height in $c_1$ plus its number of previously occupied
neighbours is at least four. The right translate $P+t_2$ is complete
by round 15, the cell by round 17 and the left translate $P+t_1$ by
round 19, at which point 87 sites are occupied.
Proposition~\ref{prop:finite-collar} therefore gives
$K(c_1)\cap\Z^2\subseteq\mathcal B_{c_1}(P)$, including both boundary
rays and the vertex. Monotonicity gives the same inclusion for every
larger seed disk centred at the origin.

These finite histories certify a width on the tables that admit them.
Whether the inner collar can be computed for every proper cone with
interior, including a halfplane, remains open. Even with computable
homogeneous collar bounds, the wave induction would still have to
distinguish the bounded-distance and unbounded-distance alternatives
of Proposition~\ref{prop:wave-invariant}. In the latter case, once the
exceptional data and required clearance are given, enumerating finite
histories finds a first supplied disk at that clearance.
For an ordinary pile the source counts themselves come from the
physical addition, so computing homogeneous collars would also leave
the pointwise stabilization question above open.

A related question arises when we fix $b$ and a finite set $S$ but allow the imposed count $n$ to vary. Is the joint relation
\[
  \bigl\{(n,x,m):m=C_b(n\mathbf1_S)(x)\bigr\}
\]
Presburger definable? In Example~\ref{ex:moving-front} we can answer this question explicitly, since $C_b(n\mathbf1_{\{s\}})=F_n$. To see the equality, observe first that $F_n$ is admissible for $(b,n\mathbf1_{\{s\}})$ and attains the pin. For any other admissible field $V\ge F_{j-1}$ and $1\le j\le n$, the positive support of $V-F_{j-1}$ contains $s$ and is closed under the preceding first-firing rules away from $s$. At a zero site the height inequality bounds the neighbouring excess by $3-c_{j-1}(x)$, so $V\ge F_j$ by induction. For $k\ge1$, nesting gives $F_n(x)\ge k$ exactly when $k\le n$ and $x\in A_{n-k+1}$. Equivalently, let $e(x)=1$ for an even horizontal coordinate and $e(x)=0$ otherwise. For $x=(x_1,y)$ the number of initial waves that miss $x$ is $h(x)=\max(0,\lceil(-y-e(x))/3\rceil)$, which gives the joint formula
\[
 C_b(n\mathbf1_{\{s\}})(x)=\max(0,n-h(x)),\qquad n\ge0 .
\]
In particular the zero pin gives the zero field.

With removals from an initially unstable periodic background, even an input with a silent vertex may have unbounded counts elsewhere, as in~\eqref{eq:checker}. 

\theoremstyle{plain}
\newtheorem{sandconjecture}[theorem]{Conjecture}
\begin{sandconjecture}\label{conj:finite-odometer}
Let a nonnegative integer configuration agree with a doubly periodic table off a finite set. If its odometer is finite at every site, its graph is Presburger definable. When unbounded, it agrees on each cone of a finite rational polyhedral subdivision of the plane with a rational affine function plus a periodic function, outside a finite set and finitely many rational strips of bounded width.
\end{sandconjecture}

Which periodic planar graphs admit a corresponding vertex decision? The circuit argument uses a plane embedding, while disk motion and the energy-game reduction bring in a further condition, the availability of two independent translations. Cairns's question about halting on the square lattice~\cite[Section~2.5]{CairnsVtwo} suggests asking whether one can decide halting for periodic unary networks on $\Z^2$ with finitely many added messages. The bounds on parallel prediction for finite piles~\cite{MN,FP,CVMoore} also raise a quantitative question for the infinite lattice. How does the running time of our vertex decision procedure depend on the input?

\paragraph{The effect of a shear.}
Shearing the high rows by $(x,y)\mapsto(x,x+y)$ leaves the four neighbours of the origin empty, so the added grain topples only the origin. At maximal density, Lupercio and Shkolnikov study a many-source limit with affine symmetry~\cite[Section~III]{LS}. In that limit, when the domain and its source measure are sheared together, the limiting profile at the image of a point has its original value~\cite[Theorem~6.3]{KLSS}.

\paragraph{Tropical curves.}
Kalinin and Shkolnikov start with height three on a lattice approximation to a bounded convex domain, take its boundary sites as sinks and add one grain at each of finitely many interior points~\cite{KS}. For suitable lattice roundings of the points, the set where the final height differs from three converges to a tropical curve through them as the mesh tends to zero, with convergence in Hausdorff distance on compact subsets of the interior. Their proof compares the rescaled toppling function with a tropical series, a concave function that vanishes on the boundary and is locally piecewise linear with integral slopes in the interior. They identify the corner locus of this series with the limiting curve. On the whole lattice the height-three pile falls in the first alternative of Theorem~\ref{thm:dichotomy} after a single grain is added, since every site then topples infinitely often, as in the proof of Proposition~\ref{prop:zero-site}. On a bounded domain the avalanche stops, and conservation of grains shows that the sinks receive the added grains together with the total deficit below height three at the nonsink sites.

In the second alternative the odometer is bounded, so there is a uniform bound on the number of grains sent across any lattice edge in either direction. Each periodic table $c_i$ in~\eqref{eq:phases} has the same mean height as $b$, since the Laplacian of a periodic function sums to zero over a period cell. In the two wedge examples the signed height defects also sum to zero over each period of a distant edge. Outside a finite neighbourhood of the source, the final heights in Example~\ref{ex:pointed-wave} differ from $b$ by $\Delta\mathbf1_A$, and those in Example~\ref{ex:plane-wedge} differ from $c_1$ by $\Delta\mathbf1_W$.

To see the cancellation, take a band about one edge, wide enough that sufficiently far along the edge the indicator is constant within one lattice step of each side. There the indicator and its neighbouring values repeat under translation by a lattice period $\tau$ pointing along the ray. The defining inequality for $A$ gives edge periods $(-3,2)$ and $(-3,-2)$, while for $W$ the periods are $(-3,-4)$ and $(3,-4)$, since each block extends three sites farther on either side than the block four rows above. Sum the Laplacian of the indicator over the sites $x$ in the band with $c\le x\cdot\tau<c+\tau\cdot\tau$, for sufficiently large $c$. Each neighbouring pair inside contributes twice with opposite signs, and translation by $\tau$ pairs the contributions at the two ends. The only remaining pairs cross a side, where their contribution is zero. The resulting defects recall sandpile strings~\cite{CPS} and the edges of tropical sandpile curves~\cite{KS}. In the first example the odometer has a unit step across the edge, and in the second the same is true of $u_H-p_1$, whereas a tropical series is continuous across its edge and changes slope there. At the vertex of either propagation cone the two outgoing rays cannot satisfy tropical balancing with positive weights, since their directions are not opposite.

When a finite addition makes a periodic pile explode on the whole lattice, under what conditions do the interfaces between periodic regions in expanding domains with sinks converge after rescaling to a tropical curve, and which height tables fill its faces?

\appendix
\section{A translating seed and a one-counter game}\label{sec:game}

When a finite seed produces a translate of itself, we may prescribe all its forward copies at once. We shall use the following form of the one-dimensional energy-game theorem of Abdulla, Atig, Hofman, Mayr, Narayan Kumar and Totzke~\cite[Definition~5 and Theorem~5]{AAG}.

\begin{quote}
Consider a two-player finite-control game with one nonnegative counter and a separate integer energy. Every position has a move. Each move changes the counter and energy by at most one in absolute value, may require the counter to be zero, and is enabled independently of the energy. Player~1 wins by keeping the energy nonnegative at every prefix. For each control state, the pairs of initial counter value and nonnegative initial credit from which Player~1 wins form a semilinear set. There is also an algorithm to decide whether a specified pair is winning.
\end{quote}

The distinction between the two conclusions matters here. The semilinearity proof supplies the existence of a finite description, while the decision procedure answers one fixed-credit query at a time.

\begin{creditremark}[The finite challenge at the cutoff]
In the simulation used in \cite[Lemma~10]{AAG}, fix a pair of control states
$(p,p')$ and let $k=W_{p,p'}(\ell)$ be the least winning credit for the
defender at the cutoff level $\ell$. For $0<k<\infty$, the challenge in
display~(7) of the arXiv version, display~(8) in the proceedings, takes the
following form. The challenger follows a path ending at a state $r_0$ with
no outgoing move, so the full list of edges is
\[
 r_k=(p,p',0),\qquad r_i\xrightarrow{\$,\,0}r_{i-1}
                 \quad (1\le i\le k).
\]
Each edge leaves the challenger's counter fixed and requires a matching
reply that costs the defender one unit. Thus credit $k-1$ fails on the
last reply, whereas credit $k$ pays for every reply and leaves zero when
the path ends. The entry edge counts among these $k$ edges. For $k=0$
we omit the path, and when no finite credit wins, the repeatable
unit debit of the same construction exhausts any finite credit.

At a higher level $\ell+jK$ in the same residue class, where $K$ is the
period of the construction, Lemma~8(2) of \cite{AAG} gives
$W_{p,p'}(\ell+jK)\ge W_{p,p'}(\ell)$. Hence a credit that fails the
finite challenge also loses at that level. The reduction then uses
semilinearity of the maximal strong simulation relation between two
one-counter nets, proved by Hofman, Lasota, Mayr and Totzke
\cite[Theorem~29]{HLMT} and invoked as Theorem~9 in \cite{AAG}.
\end{creditremark}

\begin{proposition}[A translating seed]\label{thm:translate}
Let $b\colon\Z^2\to\{0,1,2,3\}$ be doubly periodic and $S\subset\Z^2$ finite. Write $A_S=\mathcal B_b(S)$. If $S+t\subseteq A_S$ for a nonzero period $t$ of $b$, then $A_S$ is Presburger definable. Given $b,S,t$ satisfying this hypothesis and a site $x$, one can decide whether $x\in A_S$.
\end{proposition}

For the high rows of Section~\ref{sec:intro}, take $S=\{(0,0)\}$ and $t=(1,0)$. Each site of the row $y=0$ reaches the next in either direction, and the row is closed since each adjacent site on another row has height zero and only one neighbour on the occupied row. We therefore obtain $A_S$ as the whole row $y=0$, even when we prescribe the whole positive ray at the outset.

In general, covariance under $t$ and monotonicity give
\[
  A_S+t=\mathcal B_b(S+t)\subseteq A_S.
\]
On each coset of $\Z t$ the occupied sites therefore begin at a threshold and extend in the direction of $t$, unless the coset is entirely occupied or entirely vacant.
In particular $S^+=\bigcup_{n\ge0}(S+nt)$ lies in $A_S$ by induction, and since $A_S$ is closed and $S\subseteq S^+$, the forward copies give the same closure $\mathcal B_b(S^+)=A_S$. We may now suppose $S$ is nonempty, since the empty seed has empty closure.

To describe the forward copies, write $t=\nu\xi$ with $\nu>0$ and $\xi$ primitive, and complete $\xi$ to a lattice basis $(\xi,\zeta)$. Every site then has unique coordinates
\[
      x=(\nu m+\alpha)\xi+y\zeta,\qquad
      0\le\alpha<\nu,\qquad m,y\in\Z.
\]
We call $m$ the longitude. At a fixed pair $(\alpha,y)$ the table is independent of $m$, and its dependence on $y$ is periodic because a positive multiple of $\zeta$ is a period of $b$. Let $\mathcal G$ be the finite set of pairs $j=(\alpha,y_j)$ occurring in $S$, and let $m_j$ be the least longitude of a seed in that pair. The forward copies in $S^+$ then occupy precisely the longitudes $m\ge m_j$ in the corresponding pairs.

The attacker wins on entering the seed set $S^+$, and the defender wins if play continues forever without entering it. At any site $x$ outside the seed set, the defender offers $b(x)+1$ distinct physical incidences, from which the attacker chooses one and moves to its endpoint. From a site outside $A_S$ the defender can always offer absent neighbours, since at most $3-b(x)$ neighbours belong to $A_S$. If $x$ first enters the closure in round $j_{\rm act}>0$, at least $4-b(x)$ neighbours entered earlier, and every offer must include one of them. Thus the attacker can decrease the entry round at each move until a seed is reached. Since occupancy depends on only four neighbours, every occupied site has a finite entry round even for the infinite seed $S^+$. The defender therefore wins exactly on the complement of $A_S$.

We first forget longitude but retain the players' choices. A finite control state $\mathfrak s$ records whose turn it is, any offered set and the residue $\alpha$. The changes in $y$ and $m$ on an edge are bounded, so once a physical move has been chosen we can subdivide it into steps of transverse size at most one. Each intermediate state has a unique successor, the longitude change is applied only once, and only an original site state can be a goal. At $(\mathfrak s,y,m)$ the available moves depend only on $(\mathfrak s,y)$, periodically in $y$. After projection to $(\mathfrak s,y)$ the attacker aims to reach any of the pairs in $\mathcal G$ at an original site state. Write $\mathsf{Win}$ for the positions from which the attacker can force such a visit.

\begin{lemma}[The transverse game]\label{lem:transverse-time}
For each control state $\mathfrak s$, the set of $y$ with $(\mathfrak s,y)\in\mathsf{Win}$ is effectively ultimately periodic on both tails. There is a computable integer $T_{\rm hit}$ such that from every $(\mathfrak s,y)\in\mathsf{Win}$ the attacker can reach a projected goal within $T_{\rm hit}(1+|y|)$ moves.
\end{lemma}

\begin{proof}
We first recognise where the defender can avoid the goals. A \emph{trap} is a set disjoint from the goals that contains some successor of each defender position in the set and every successor of each attacker position in the set. To see that every position outside $\mathsf{Win}$ belongs to a trap, start with the goals and at each round adjoin the attacker positions with some successor already present and the defender positions with all successors already present. From any position entering at a finite round, decreasing entry rounds give a finite winning strategy tree. Finite branching makes the complement of the increasing union a trap, so the union is $\mathsf{Win}$.

To test whether a trap contains $(\mathfrak s,y)$, encode a candidate trap by a word indexed by $y\in\Z$, with a letter at each level listing the control states kept there. Both successor conditions at a level can be checked from three consecutive letters, so a finite directed graph can read the word by remembering the last two letters and the period residue. On the finite interval containing the goals and the marked level, we forbid each goal state at its specified position and require the marked letter to contain $\mathfrak s$. A word satisfying these finite tests extends to both infinite tails precisely when a cycle reaches its left interface state and its right interface state reaches a cycle.

As the mark moves along either tail, only its distance from the fixed goal interval varies. Reachability across that distance is given by a power of a finite Boolean matrix, so enumerating its powers up to the first repetition gives a threshold and a period for the positions that belong to a trap. The complementary set $\mathsf{Win}$ has the same threshold and period.

Choose a common period $p$ for the transitions and the membership tests on both tails, then choose $Y\ge0$ so that the tests are periodic for $|y|>Y$ and all goals satisfy $|y|\le Y$. In the positive tail take one winning representative of each occurring control state and residue, with $Y+p<y\le Y+2p$. Since each step changes $y$ by at most one, every branch of a finite winning strategy tree must visit level $y-p$ before it reaches a goal. We truncate each branch at its first such visit. The continuation of the strategy shows that every leaf is still in $\mathsf{Win}$, so we can find such a tree by enumeration with the membership test at first-passage leaves. Up to its leaves the tree stays above $Y$, so translating by positive multiples of $p$ gives first-passage trees of the same depth at every higher representative of this type. In the negative tail we take representatives with $-Y-2p\le y<-Y-p$ and stop at level $y+p$.

Let $B$ bound the depths of all these trees, taking $B=0$ if there are none. For the winning positions with $|y|\le Y+2p$, find complete goal-reaching trees by enumeration and let $B_0$ bound their depths, with the same empty-family convention. Each passage outside this central interval moves $p$ levels towards it, so at most $|y|$ passages are needed before we can follow a central tree to a goal. This gives the bound $T_{\rm hit}=B+B_0+1$.
\end{proof}

\begin{proof}[Proof of Proposition~\ref{thm:translate}]
The projected game tells us when the longitude can matter. If $(\mathfrak s,y)\notin\mathsf{Win}$, the defender can avoid every projected goal, whatever $m$ may be. Inside $\mathsf{Win}$ the time bound gives an upper limit on the longitude of a winning defensive position. Let $d_{\rm long}$ bound the absolute longitude change per subdivided move, choose $\lambda_0\ge\max(0,\max_{j\in\mathcal G}m_j)$ and put
\[
        \lambda_{\max}(y)=\lambda_0+d_{\rm long}T_{\rm hit}(1+|y|).
\]
If $m>\lambda_{\max}(y)$, the attacker can force a projected goal before the longitude can fall below its threshold $m_j$. Hence $m\le\lambda_{\max}(y)$ at every position of $\mathsf{Win}$ where the defender can win the original game. The bound holds at every prefix of a winning defence while the projection stays in $\mathsf{Win}$, since the continuation is itself a winning defence.

To store the transverse position in the counter of a one-counter automaton, choose a fixed central interval containing zero, all goals and all exceptions to the periodic descriptions. Inside this interval finite control records $y$ and the counter remains zero. On each tail we store the side and the period residue in finite control, so the counter need only record the distance from the first tail level. Thus the counter starts at zero on entry to the tail and increases by one on each outward step. An inward step uses an ordinary decrement when the counter is positive, while at zero it uses a zero-test move to return to the adjacent central level with the counter still zero. A transverse step of size zero leaves the counter unchanged. We thus retain every available move, membership in $\mathsf{Win}$ and the original site states at which to test for a goal.

In the energy game the attacker is Player~0 and the defender is Player~1. The structural counter and finite control determine the available moves, while the energy records the slack below the upper bound on a winning defender's longitude in $\mathsf{Win}$. Its initial value is
\[
                        \mathsf{en}=\lambda_{\max}(y)-m.
\]
At a starting position in $\mathsf{Win}$ with $\mathsf{en}<0$ the attacker already wins by the longitude bound. On a move of longitude increment $\Delta m$ that stays in $\mathsf{Win}$ we add $\lambda_{\max}(y')-\lambda_{\max}(y)-\Delta m$ to the energy. Finite control and the chosen move determine the increment, since they determine $|y'|-|y|$. An exit from $\mathsf{Win}$ has weight zero and leads to a safe absorbing state with a zero loop.

On entry to a goal $j$, including at the start, the attacker can challenge the longitude before the original owner's turn. The attacker may continue at no cost or move to the absorbing state with a debit of $\lambda_{\max}(y_j)-m_j+1$. After the debit the energy is
\[
                     m_j-m-1.
\]
The challenge is available at every longitude in the goal column, but the debit makes the credit negative precisely at the forbidden longitudes $m\ge m_j$ and leaves it nonnegative elsewhere in the column.

\hypertarget{negative-site-game}{}For the integer heights of Corollary~\ref{cor:debt}, a site of negative height can enter the closure only as a seed. On entry the original game therefore tests membership in $S^+$ and sends play to a safe absorbing state if the test fails. The projected game likewise tests for a projected goal before the safe move, and the energy game allows the attacker to challenge on entry to a goal column before that move. With the debit just computed the attacker wins the challenge precisely when $m\ge m_j$, and the defender is safe otherwise. These rules use only finite control and preserve the correspondence between defensive wins and sites outside the closure.

Since there are only finitely many edge weights, a finite subdivision suffices to give every edge one of the energy changes $-1,0,1$. We keep the edges of weight zero or unit magnitude and replace each remaining edge by a chain of unit changes of the same sign. The owner chooses the edge on the first step, where its structural counter test and update take place, and the remaining steps are forced with the counter fixed. Energy varies monotonically along the chain, so nonnegativity at its endpoints is equivalent to nonnegativity throughout.

It remains to give every formal position a successor. Every reachable position already has one, since each site choice offers a move, each intermediate state has a successor and the absorbing state has its loop. At fixed control the available moves depend only on whether the counter is zero or positive. If an inconsistent pair of control and counter is deadlocked, we therefore give it an edge to the absorbing state, using a zero test at zero and a decrement at positive counter. These additions preserve every move on valid encodings.

The table gives the transitions before subdivision into unit weights. Player~0 chooses an offered direction on its first displacement step, and this choice determines every later step of the move. The displacement weight is $\lambda_{\max}(y')-\lambda_{\max}(y)-\Delta m$ while the projection stays in $\mathsf{Win}$. When the projection exits $\mathsf{Win}$, the original edge keeps its owner, counter operation and guard.
\begin{center}
\begingroup\footnotesize
\setlength{\tabcolsep}{3pt}
\renewcommand{\arraystretch}{1.12}
\begin{tabular}{@{}lcccc@{}}
\toprule
Control and move & Owner & Counter change & Zero test & Energy change\\
\midrule
Site: offer directions       & 1 & $0$  & no  & $0$\\
\shortstack[l]{Within centre, into tail\\or along one level} & 0/forced & $0$ & no & displacement\\
Tail: step out               & 0/forced & $+1$ & no  & displacement\\
Tail: step in, positive      & 0/forced & $-1$ & no  & displacement\\
Tail: return to centre       & 0/forced & $0$  & yes & displacement\\
\midrule
Goal: continue               & 0 & $0$ & no & $0$\\
Goal: challenge              & 0 & $0$ & no & $m_j-1-\lambda_{\max}(y_j)$\\
Exit from $\mathsf{Win}$              & original & original & original & $0$\\
Negative site after the goal test & forced & $0$ & no & $0$\\
Safe state: loop             & forced & $0$ & no & $0$\\
\bottomrule
\end{tabular}
\endgroup
\end{center}

A winning original defence wins the energy game because it meets the energy bound while play stays in $\mathsf{Win}$ and survives every challenge at a goal. Conversely, follow a winning energy defence against an attacker who always continues at goals. The resulting play cannot visit a forbidden longitude at a goal, since a challenge at that prefix would win for the attacker. If the projection exits $\mathsf{Win}$, the defender can continue in the projected trap, while an infinite play remaining inside avoids every forbidden goal. In either case this strategy wins the original game.

For each initial site state, the theorem quoted above gives a semilinear set of winning counter--credit pairs. The change of basis is unimodular, the modulus $\nu$ is fixed and both the counter and the credit are piecewise affine in the resulting coordinates, so the encoding of $x$ has a Presburger-definable graph. Within $\mathsf{Win}$ the winning pairs therefore pull back to the defensive wins with nonnegative initial credit. Together with the automatic defensive wins outside $\mathsf{Win}$, they give the full defensive winning set, whose complement is $A_S$. For a specified $x$ we first test the projected position and the sign of its credit. We need the fixed-credit algorithm only when the projection lies in $\mathsf{Win}$ and the credit is nonnegative, so membership can be decided without constructing a formula for the entire closure.
\end{proof}

\section{Notation}\label{sec:notation}

We use lattice points when a Euclidean region occurs in an expression with a set of sites. A period always belongs to the lattice of the table in the argument. Distances in an occupied graph can be much larger than the distances of its vertices in the plane.

\begingroup
\small
\setlength{\tabcolsep}{3pt}
\renewcommand{\arraystretch}{1.15}
\begin{longtable}{@{}>{\raggedright\arraybackslash}p{.247\linewidth}>{\raggedright\arraybackslash}p{.590\linewidth}>{\raggedright\arraybackslash}p{.125\linewidth}@{}}
\toprule
Symbol & Meaning & Section\\
\midrule
\endhead
\bottomrule
\endfoot
\multicolumn{3}{@{}l}{\textit{Heights and counts}}\\[2pt]
$u_{\rm per}$ & Lift of the torus toppling counts when the periodic pile stabilizes. & \ref{sec:counts}\\
$H_{\rm per},H,b$ & Initial periodic heights, actual heights after the finite changes, and a stable periodic background. & \ref{sec:counts}\\
$\Lambda$ & A finite-index lattice of periods in $\Z^2$. Quotient edges retain their physical multiplicities. & \ref{sec:binary-geometry}--\ref{sec:cones}\\
$N(x),\Delta f(x)$ & The four neighbours of $x$, and $\sum_{y\in N(x)} f(y)-4f(x)$. & \ref{sec:intro}--\ref{sec:counts}\\
$\sigma,D_\sigma$ & A finite nonnegative addition and its support. & \ref{sec:counts}\\
$q,a,u=u_H$ & Site being observed, positive integer threshold, and supremal legal toppling count. & \ref{sec:intro}--\ref{sec:counts}\\
$g,C_b(g),k$ & Prescribed count lower bounds, their least admissible count field, and $k=\max g$. & \ref{sec:intro}--\ref{sec:counts}\\
$F$ & A stabilizing bound for $H$ is integer-valued, with $F\ge0$ and $H+\Delta F\le3$. For $(b,g)$, admissibility requires $F\ge g$ and $b+\Delta F\le3$. & \ref{sec:counts}\\
$b_\downarrow,\rho$ & Lowered background $\min(H,b)$ and remaining addition $H-b_\downarrow$ for finite changes of both signs. & \ref{sec:examples}\\[4pt]

\multicolumn{3}{@{}l}{\textit{Binary growth and planar geometry}}\\[2pt]
$\mathcal B_c(S)$ & Least binary closed set containing the seed $S$ under the local rule with threshold $4-c(x)$. & \ref{sec:binary}\\
$J(c),U(c)$ & Union of the finite forts and its complement. Membership in the first means a finite set can protect the site. & \ref{sec:binary}\\
$\Phi,\Phi_U$ & An ordinary fort and a fort relative to the susceptible sites. & \ref{sec:binary}, \ref{sec:cones}\\
$d(r),\kappa$ & Bound for the ambient diameter of a bag, and a treewidth bound. & \ref{sec:binary-geometry}, \ref{sec:penetration}\\
$\Box_R(z)$ & Closed lattice square of maximum-norm radius $R$ about $z$. & \ref{sec:penetration}\\
$B_R(z)$ & Closed Euclidean disk of radius $R$ about $z$. & \ref{sec:cones}\\
$B_i^G(o),P(Y)$ & Intrinsic ball in the chordal graph $G$, and the neighbours in this ball of an exterior component $Y$. & \ref{sec:binary-geometry}\\
$\mathcal N(b),K(b)$ & Outward normals supporting a relative fort, and the common cone of directions having nonpositive scalar product with all those normals. & \ref{sec:cones}\\
$R_{\rm clr},N_{\rm pair}$ & Clearance from the boundary and bound for the size generated by two small separators under the hypotheses of Lemma~\ref{lem:packet-exclusion}. & \ref{sec:penetration}\\[4pt]

\multicolumn{3}{@{}l}{\textit{Waves and their boundaries}}\\[2pt]
$p_i,c_i,U_i$ & Canonical periodic count phase, its residual height table $b+\Delta p_i$, and $U(c_i)$. Start with $p_0=0$. & \ref{sec:binary}\\
$g_j,V_j,D_j$ & Pins truncated at $j$, their least field, and its binary increment $V_j-V_{j-1}$. The active sites are $\operatorname{supp}D_j$. & \ref{sec:layers}\\
$s,Y_j,A_j,F_m,c_m$ & Source, lowest full row, wave support, cumulative count, and residual heights in Example~\ref{ex:moving-front}. & \ref{sec:questions}\\
$T(x,k)$ & Scheduled time of the $k$th firing at $x$, when that event is prescribed. & \ref{sec:questions}\\
$W_h,s_h$ & Nested cones and the index of the phase on each successive difference or the final core. & \ref{sec:layers}\\
$W,W',E$ & Current cone, proposed intersection with the next propagation cone, and exceptional region used to measure depth. & \ref{sec:layers}\\
$v_0,\Pi,\mathfrak r$ & An interior direction, the closed halfplane used for replay, and the boundary ray being filled. & \ref{sec:layers}\\
$A_\circ,z_\Lambda$ & Homogeneous closure of an occupied susceptible disk, and the period vector used to translate this closure into the supplied sector. & \ref{sec:layers}\\
$A,T,P$ & First-wave cone, the three sites with a second toppling, and the nine-site seed near the source. & Ex.~\ref{ex:pointed-wave}\\
$Q_k,W,r,s$ & Four-row blocks of the staircase, their union and the two adjacent initially empty sites in the source pair. & Ex.~\ref{ex:plane-wedge}\\
$G,V,h$ & First-wave count, remaining count and height table after the first wave in the four-row example. & Ex.~\ref{ex:plane-wedge}\\
$M,\Sigma$ & Periodic mesh and the single three-row strip where the physical second topplings occur. & \ref{sec:examples}\\[4pt]

\multicolumn{3}{@{}l}{\textit{Two energy games}}\\[2pt]
$(d_x,-d_x,d_y,-d_y)$ & Four weights on the finite graph for recognizing a finite fort. Initial credit may be chosen. & \ref{sec:binary}\\
$t=\nu\xi$, $(\xi,\zeta)$ & Translating period, its positive multiplicity and a unimodular basis for the plane. & \ref{sec:game}\\
$\alpha,y,m$ & Residue, signed transverse coordinate and longitude in $x=(\nu m+\alpha)\xi+y\zeta$. & \ref{sec:game}\\
$\mathcal G,\mathsf{Win}$ & Finite projected goals and the positions from which the attacker can force a visit. & \ref{sec:game}\\
$T_{\rm hit},\lambda_{\max}(y),\mathsf{en}$ & Constant in the linear projected time bound, longitude ceiling, and scalar energy in the one-counter game with specified initial credit. & \ref{sec:game}\\
\end{longtable}
\endgroup

\begin{samepage}
\section*{Acknowledgements}
The author's work was supported by the Simons Foundation under grant SFI-MPS-T-Institutes-00007697 and by the Ministry of Education and Science of the Republic of Bulgaria under grant \mbox{DO1-239/10.12.2024}. The author thanks Cinvestav for sabbatical leave, during which most of this work was performed, and the Institute for the Mathematical Sciences of the Americas (IMSA) at the University of Miami for hospitality and support during the preparation of this work. He thanks Mikhail Shkolnikov for helpful conversations.\par
\end{samepage}

\end{document}